\documentclass[11pt,reqno]{amsart}

\usepackage{amsmath,amssymb,mathtools,mathrsfs}
\usepackage{microtype}
\usepackage{enumitem}
\usepackage{booktabs}
\usepackage{hyperref}
\usepackage[nameinlink,capitalise,noabbrev]{cleveref}
\hypersetup{hidelinks,pdfauthor={Yu-Chen Sun},
  pdftitle={Lagrange's four-square theorem with two prime and two almost-prime variables}}

\allowdisplaybreaks
\numberwithin{equation}{section}

\newtheorem{theorem}{Theorem}[section]
\newtheorem{proposition}[theorem]{Proposition}
\newtheorem{lemma}[theorem]{Lemma}

\newtheorem*{lemma*}{Lemma}
\theoremstyle{definition}

\newtheorem{remark}[theorem]{Remark}

\newcommand{\Z}{\mathbb Z}
\newcommand{\F}{\mathbb F}

\newcommand{\1}{\mathbf 1}

\newcommand{\eps}{\varepsilon}

\makeatletter
\@namedef{subjclassname@2020}{\textup{2020} Mathematics Subject Classification}
\makeatother

\title[Lagrange's four-square theorem with two prime and two almost prime variables]
      {Lagrange's four-square theorem with two prime and two almost prime variables}
\author[Y.-C. Sun]{Yu-Chen Sun}
\address{School of Mathematics, University of Bristol, Fry Building,
Woodland Road, Bristol BS8 1UG, UK}
\email{yuchensun93@163.com}
\date{}

\begin{document}
\begin{abstract}
Every sufficiently large integer $N\equiv4\pmod{24}$ is a sum
$p_1^2+p_2^2+A^2+B^2$, where $p_1,p_2$ are distinct primes and each of $A,B \in P_r$ for some
absolute constant $r$. 
\end{abstract}
\maketitle

\section{Introduction}
Lagrange's four-square theorem \cite{Lagrange} states that every positive
integer $N$ can be written as
\begin{equation}\label{eq:lagrange}
N=x_1^2+x_2^2+x_3^2+x_4^2,\qquad x_1,x_2,x_3,x_4\in\Z.    
\end{equation}
If all four variables are primes exceeding $3$, then $N\equiv4\pmod{24}$,
since $p^2\equiv1\pmod{24}$ for every prime $p>3$. It is conjectured that
every sufficiently large integer in this residue class is a sum of four
prime squares.

Write $\Omega(m)$ for the number of prime factors of $m$ counted with
multiplicity, and let $P_r=\{m\in\Z_{\ge1}:\Omega(m)\le r\}$.
For every sufficiently large $N\equiv4\pmod{24}$, Br\"udern and Fouvry
\cite{BF} proved that \eqref{eq:lagrange} holds with all four $x_i$ in $P_{34}$. For subsequent improvements and further references, see \cite{TZ}.
Tsang and Zhao \cite{TZ} reduced $34$ to $4$. Ching \cite{ChingFour} further showed that one may take
\[
 x_1,x_2,x_3\in P_3,\qquad x_4\in P_4.
\]

If $x_1$ is required to be prime, Heath-Brown and Tolev \cite{HBT}
obtained $x_2,x_3,x_4\in P_{101}$, and Tsang and Zhao \cite{TZ}
obtained $x_2,x_3,x_4\in P_5$. With $x_1$ prime and $x_2\in P_2$,
Ching \cite{Ching} obtained $x_3x_4\in P_{182}$ and Tian \cite{Tian}
improved this to $x_3x_4\in P_{169}$. For earlier bounds see also
\cite{Cai}.

With two prime variables the equation becomes
\begin{equation}\label{eq:four}
 N=p_1^2+p_2^2+A^2+B^2.
\end{equation}
For all sufficiently large $N\not\equiv0,1,5\pmod8$, Greaves
\cite{Greaves} found $\gg N/(\log N)^{5/2}$ pairs of primes
$p_1,p_2\le\sqrt{N/2}$ for which $N-p_1^2-p_2^2$ is a sum of two
squares. Shields \cite{Shields} and Plaksin \cite{Plaksin} independently
obtained asymptotic formulae for the number of representations in \eqref{eq:four}.

For a single prime summand, Blomer, Grimmelt, Li and Rydin Myerson
\cite{BGLM} proved that there is an absolute constant $\beta>0$
such that every sufficiently large $n\equiv1,3\pmod6$ has a representation
\[
 n=p+a^2+b^2,\qquad P^-(ab)>n^\beta,
\]
where $p$ is prime, $a,b$ are positive integers and $P^-(m)$ denotes
the least prime factor of $m$.

For the four-square equation \eqref{eq:four}, Heath-Brown and Tolev \cite{HBT}
singled out the open problem of finding an absolute $R$ such that every
sufficiently large $N\equiv4\pmod{24}$ admits a representation with
$p_1,p_2$ prime and $A,B\in P_R$. The difficulty they identified
is to control the prime divisors of both $A$ and $B$ in a representation
of $N-p_1^2-p_2^2$. We prove the following result.

\begin{theorem}\label{thm:main}
There is an absolute constant $\alpha>0$ such that, for every sufficiently
large $N\equiv4\pmod{24}$, equation \eqref{eq:four} has a solution in
distinct primes $p_1,p_2$ and positive integers $A,B$ satisfying
\begin{equation}\label{eq:main}
 P^-(AB)>N^\alpha,\qquad p_1p_2AB\ \text{is squarefree}.
\end{equation}
In particular, $\max\{\Omega(A),\Omega(B)\}\le\lfloor1/(2\alpha)\rfloor$.
\end{theorem}

\begin{remark}
Our argument also gives the existence assertion of
\cite[Theorem~1.1]{BGLM}. There is an absolute constant $\beta>0$
such that every sufficiently large $n\equiv1,3\pmod6$ has a representation
\[
 n=p+A^2+B^2,\qquad P^-(AB)>n^\beta,
\]
where $p$ is prime and $A,B$ are positive integers. We leave the proof to interested readers.
\end{remark}

Let us briefly discuss the ideas of the proof.
Write $N=p_1^2+p_2^2+A^2+B^2$ with $p_1,p_2$ prime and $A,B \in \Z$. We apply the following three steps to sieve out $A,B$ with small prime factors.

\smallskip
\noindent\textit{Step 1. Pre-sieving.}
We use a $W$-trick to restrict the prime pair $(p_1,p_2)$ to residue
classes for which the Legendre symbol for all $p \mid W$ having 
\[
 \left(\frac{N-p_1^2-p_2^2}{p}\right)=-1 \qquad
\]
where $W=\prod_{3<p \leq w}p$ and $w \to \infty$ with $N \to \infty$. If $N-p_1^2-p_2^2=A^2+B^2$ and $p\mid AB$, then
$A^2+B^2$ is a square modulo $p$. Thus $(AB,W)=1$ for every such
representation. The congruence $A^2+B^2\equiv2\pmod{24}$ also gives
$(AB,6)=1$ when $p_1,p_2>3$.

\smallskip
\noindent\textit{Step 2. Constructing representations.}
Choose $H$ to be a product of distinct primes congruent to $1$ modulo $4$.
The sieve gives prime pairs $(p_1,p_2)$ for which $N-p_1^2-p_2^2=2Ht$
with $t$ a sum of two squares. For each pair choose one representation
$t=a^2+b^2$, and let $\mathcal T$ consist of the resulting points
$\mathbf v=(p_1,p_2,a,b)$.

Each prime dividing $H$ splits in $\Z[i]$. Let $\Gamma$ consist of the
Gaussian integers of norm $H$ obtained by choosing one factor from each
conjugate pair and multiplying the chosen factors. For $\gamma\in\Gamma$, let
\[
 A_\gamma+iB_\gamma=(1+i)\gamma(a+ib).
\]
Taking norms gives $A_\gamma^2+B_\gamma^2=N-p_1^2-p_2^2$. Let $Z(\mathbf v)$
count the $\gamma\in\Gamma$ for which no prime $p\le N^\alpha$ divides
$A_\gamma B_\gamma$. We seek a point of $\mathcal T$ with $Z(\mathbf v)>0$.

\smallskip
\noindent\textit{Step 3. Counting the points with $Z=0$.}
We enlarge $\mathcal T$ to a set $\mathcal B$ by allowing $x,y$ to be
$N^\alpha$-rough integers in the prescribed residue classes in place
of the primes $p_1,p_2$, while retaining $P^-(a^2+b^2)>N^\alpha$.
For fixed sufficiently small $\alpha$, the two sets have comparable size.
Since $\mathcal T\subseteq\mathcal B$,
\[
 \#\{\mathbf v\in\mathcal T:Z(\mathbf v)>0\}
 \ge |\mathcal T|-\#\{\mathbf v\in\mathcal B:Z(\mathbf v)=0\}.
\]
The first two moments of $Z$ on $\mathcal B$ give an upper bound of
$|\mathcal T|/2$ for the number of points in $\mathcal B$ with $Z=0$.
A final count leaves a prime pair and a choice of $\gamma$ for which
$p_1p_2|A_\gamma B_\gamma|$ is squarefree.

To bound $|\mathcal T|$ from below, we combine
the half-dimensional sieve with the vector sieve. A switching argument
of the type introduced by Chen \cite{Chen} and used by Greaves
\cite{Greaves} removes the remaining terms for which $t$ has a prime
factor congruent to $3$ modulo $4$.
To bound $|\mathcal B_0|$, we estimate the first two moments of $Z$
on $\mathcal B$. The lattice estimates use a bound for theta series
due to Waibel \cite{Waibel} and the fundamental lemma of sieve theory.

The rest of the paper is organized as follows.
Section~\ref{sec:setup} introduces the notation, the admissible residue
classes and the candidate prime pairs.
Section~\ref{sec:reduction} states Propositions~\ref{prop:primepairs}
and~\ref{prop:rotations} and deduces Theorem~\ref{thm:main} from them.
Section~\ref{sec:ap} estimates the sizes of the residue class sets and
proves the distribution estimate used in Section~\ref{sec:switch} to
establish Proposition~\ref{prop:primepairs}.
Section~\ref{sec:lattice} estimates the lattice counts for one and
two choices of $\gamma$. Section~\ref{sec:finish} uses these
estimates to prove Proposition~\ref{prop:rotations}.

\section{Notation and candidate prime pairs}\label{sec:setup}

Throughout, $N$ is a sufficiently large integer with $N\equiv4\pmod{24}$.
Let $X=\sqrt N$ and $I=[X/4,X/3]$. The letters $p$ and $r$ denote primes.
As usual, $\mu$ is the M\"obius function and $\varphi$ is Euler's
totient function. All implied constants are absolute unless a
dependence is indicated.

Write $L=\log N$ and $w=(\log L)^4$. We choose $W$ to handle
the small-prime conditions and a possible exceptional real character,
and $H$ to provide Gaussian rotations. Let
\begin{equation}\label{eq:parameters}
 \begin{aligned}
 W_0&=\prod_{5\le p\le w}p, & k&=\left\lceil\frac{4\log L}{\log 2}\right\rceil,\\
 B_0&=\exp(10w), & T&=\exp(\sqrt{\log X}).
 \end{aligned}
\end{equation}
By the Landau--Page theorem \cite[Theorem~1.2]{DF}, there is an absolute
$b_0>0$ such that, for any fixed $0<b\le b_0$, the primitive Dirichlet
$L$-functions of conductor at most $T$ have at most one zero in
\begin{equation}\label{eq:exceptional-region}
 \Re s>1-\frac{b}{2\sqrt{\log X}},\qquad |\Im s|\le T.
\end{equation}
Fix such a $b$. If there is a zero in \eqref{eq:exceptional-region},
write $\beta_*$ for this exceptional zero and $\chi_*$ for the corresponding
primitive character, of conductor $f_*$. The character is real, and $\beta_*$ is real
and simple. Let
\[
 J=\int_I\frac{dt}{\log t},\qquad
 J_*=\int_I\frac{t^{\beta_*-1}}{\log t}\,dt
 \quad\text{when $\chi_*$ exists}.
\]
Terms involving $\chi_*$ or $J_*$ are omitted when there is no such zero.

If $\chi_*$ exists and $f_*\le B_0^{100}$, let
\[
 W=W_0\prod_{\substack{p\mid f_*\\p>w}}p.
\]
In all other cases take $W=W_0$. Thus $W$ is squarefree, $(W,6)=1$ and
$\log W\ll w$, since $\log W_0\ll w$ and the extra product is at most
$B_0^{100}$.
Choose $k$ distinct
primes $r\in[L^2,2L^2]$ with $r\equiv1\pmod4$ and $r\nmid NW$, and let
\begin{equation}\label{eq:modulus}
 H=\prod_r r,\qquad M=24WH^2.
\end{equation}
Indeed, the prime number theorem modulo $4$ gives $\gg L^2/\log L$
primes $r\equiv1\pmod4$ in the interval, of which at most $\log(NW)/(2\log L)$
divide $NW$. Thus
\[
 \log H\ll(\log L)^2,\qquad
 \sum_{r\mid H}r^{-1}\le kL^{-2},\qquad
 \log M\ll w=o(\sqrt{\log X}).
\]
Since $\log W_0=(1+o(1))w$, we have $24W_0H^2\le B_0$ for large $N$.
Consequently $M\le B_0$ if $W=W_0$, and $M\le B_0^{101}<T$ in all cases for large $N$.

Let $\mathcal C$ consist of the pairs $(x_0,y_0)\bmod M$ with
$(x_0y_0,M)=1$ and
\begin{align}
 \left(\frac{N-x_0^2-y_0^2}{p}\right)&=-1 &&(p\mid W),\label{eq:nonsquare}\\
 r&\parallel N-x_0^2-y_0^2 &&(r\mid H).\label{eq:exact}
\end{align}
Here $r\parallel n$ means $v_r(n)=1$.

If $\chi_*$ exists and $f_*\le B_0^{100}$, then $f_*\mid M$.
Indeed, the odd part of a primitive real conductor is squarefree, its
$2$-part divides $8$, and every prime $p>3$ dividing $f_*$ divides $W$.
In this case let
\begin{equation}\label{eq:exceptional-classes}
 \mathcal C_0=\{(x_0,y_0)\in\mathcal C:
       \chi_*(x_0)=\chi_*(y_0)=-1\},\qquad J'=J+J_*.
\end{equation}
These signs make the exceptional term positive for both prime variables.
In all other cases let $\mathcal C_0=\mathcal C$ and $J'=J$.
Since $0<J_*\le J$ whenever $\chi_*$ exists, we always have $J\le J'\le2J$.
Lemma~\ref{lem:C_0_size} will show that $\mathcal C_0$ is nonempty
and $|\mathcal C_0|\gg|\mathcal C|$.

Let $\chi_4$ denote the nonprincipal character modulo $4$.
For a prime $p$, write $\Z_p=\Z/p\Z$ and let $\Z_p^*$ be its group of units.
For odd $p$ and $n\in\Z$, let
\[
 \nu_p(n)=\#\{(u,v)\in(\Z_p^*)^2:u^2+v^2\equiv n\pmod p\}.
\]
For squarefree $d$ coprime to $M$ define
\[
 g(d)=\prod_{p\mid d}g(p),\qquad
 g(p)=\frac{\nu_p(N)}{(p-1)^2}.
\]
For $j=1,3$ use the notation
\begin{equation}\label{eq:localg}
 \begin{gathered}
 \mathcal P_j=\{p\nmid M:p\equiv j\pmod4\},\\
 P_j(z)=\prod_{\substack{p<z\\p\in\mathcal P_j}}p,\qquad
 V_j(z)=\prod_{p\mid P_j(z)}(1-g(p)).
 \end{gathered}
\end{equation}

For fixed $0<\delta<\eta<1/100$, let
\begin{equation}\label{eq:prime-scale}
 X_M=\frac{(J')^2}{\varphi(M)^2},\qquad
 \mathcal Y=X_M V_3(N^{1/2-\eta})V_1(N^\delta).
\end{equation}

For $\xi\in\mathcal C_0$, consider the ordered
pairs of distinct primes $p_1,p_2\in I$ satisfying
\begin{equation}\label{eq:candidate-pairs}
 \begin{gathered}
 (p_1,p_2)\bmod M=\xi,\qquad
 t=\frac{N-p_1^2-p_2^2}{2H},\qquad \mu^2(t)=1,\qquad (p_1p_2,t)=1,\\
 p\mid t\quad\Longrightarrow\quad p\equiv1\pmod4\ \text{ and }\ p\ge N^\delta .
 \end{gathered}
\end{equation}
The conditions defining $\mathcal C$ imply that $t$ is a positive
integer with $(t,M)=1$ and $t\equiv1\pmod4$; see
\eqref{eq:tproperties}. Each pair in \eqref{eq:candidate-pairs}
has a representation $t=a^2+b^2$, since all prime divisors of $t$
are $1\pmod4$. Choose one such representation for each pair and let
$\mathcal T_\xi$ be the set of the resulting points $(p_1,p_2,a,b)$.
Thus $|\mathcal T_\xi|$ counts the ordered prime pairs, each exactly once.

We use the factors of $H$ to obtain further representations of
$N-p_1^2-p_2^2$. Fix a factorization $r=\pi_r\overline{\pi_r}$ in $\Z[i]$ for each $r\mid H$.
Let
\begin{equation}\label{def:Gamma}
\Gamma:=\left\{\prod_{r\mid H}\xi_r:
             \xi_r\in\{\pi_r,\overline{\pi_r}\}\right\}.    
\end{equation}
By unique factorization in $\Z[i]$, the elements of $\Gamma$ are
pairwise nonassociate, and
\[
 |\Gamma|=2^k\asymp L^4.
\]

For $\mathbf v=(x,y,a,b)\in\Z^4$ and $\gamma\in\Gamma$ write
\begin{equation}\label{eq:rot}
 A_\gamma(a,b)+iB_\gamma(a,b)=(1+i)\gamma(a+ib).
\end{equation}
For fixed $0<\alpha<\delta$, let $z=N^\alpha$ and define
\[
 Z(\mathbf v)=\#\{\gamma\in\Gamma:
       p\nmid A_\gamma(a,b)B_\gamma(a,b)\ \text{for every prime }p\le z\}.
\]
If $\mathbf v=(p_1,p_2,a,b)\in\mathcal T_\xi$, then each $\gamma$
counted by $Z(\mathbf v)$ gives
\[
 A_\gamma^2+B_\gamma^2=2H(a^2+b^2)=N-p_1^2-p_2^2,\qquad
 P^-(|A_\gamma B_\gamma|)>z.
\]

\section{Two propositions and the proof of Theorem~\ref{thm:main}}\label{sec:reduction}

We first give a lower bound for $|\mathcal T_\xi|$. The second
proposition bounds the number of points with $Z=0$ in at least half
the classes $\xi\in\mathcal C_0$. Both estimates use the quantity $\mathcal Y$
defined in \eqref{eq:prime-scale}, which is independent of $\xi$ and
$\alpha$. For fixed $\delta,\eta$, we have $\mathcal Y=N^{1-o(1)}$
by \eqref{eq:prime-scale-size}.

\begin{proposition}\label{prop:primepairs}
There are absolute constants $0<\delta<\eta<1/100$ and $c_*>0$ such
that, for all sufficiently large $N$ and every $\xi\in\mathcal C_0$,
\begin{equation}\label{eq:prescribed-rough-lower}
 |\mathcal T_\xi|\ge c_*\mathcal Y .
\end{equation}
\end{proposition}

\begin{proposition}\label{prop:rotations}
Fix $0<\delta<\eta<1/100$ and $0<\eps<1$. There is an
$\alpha_0=\alpha_0(\delta,\eta,\eps)\in(0,\delta]$ such that,
for every fixed $0<\alpha<\alpha_0$ and all sufficiently large $N$
in terms of $\delta,\eta,\eps,\alpha$,
\[
 \#\{\mathbf v\in\mathcal T_\xi:Z(\mathbf v)>0\}
 \ge |\mathcal T_\xi|-\eps\mathcal Y
\]
holds for at least half the classes $\xi\in\mathcal C_0$.
This holds for any choice of the representations defining
the sets $\mathcal T_\xi$.
\end{proposition}

\begin{proof}[Proof of Theorem~\ref{thm:main}]
Fix $\delta,\eta,c_*$ as in Proposition~\ref{prop:primepairs}.
Take $\eps=\min\{1/2,c_*/2\}$ and fix $0<\alpha<\alpha_0$
as in Proposition~\ref{prop:rotations}. For sufficiently large $N$,
Lemma~\ref{lem:C_0_size} gives $\mathcal C_0\ne\emptyset$.
The two propositions therefore give a class $\xi\in\mathcal C_0$ for which
\[
 \#\{\mathbf v\in\mathcal T_\xi:Z(\mathbf v)>0\}
 \ge |\mathcal T_\xi|-\eps\mathcal Y
 \ge \tfrac12c_*\mathcal Y.
\]
For each such point choose one $\gamma$ counted by $Z(\mathbf v)$
and let $A=|A_\gamma|$, $B=|B_\gamma|$. Then $A,B$ are positive,
and \eqref{eq:rot} gives
\[
 N=p_1^2+p_2^2+A^2+B^2,\qquad P^-(AB)>N^\alpha.
\]
The chosen representations have distinct ordered pairs $(p_1,p_2)$.
Since $2H$ and $t$ are squarefree and $(t,2H)=1$, the integer
$A^2+B^2=2Ht$ is squarefree. In particular, $(A,B)=1$.

It remains to make $AB$ squarefree and coprime to $p_1p_2$.
Fix $0<\eps_1<\alpha/2$, and write
\[
 r_2(m)=\#\{(a,b)\in\Z^2:a^2+b^2=m\}.
\]
For $m\ge1$, the divisor bound gives
$r_2(m)\le4\sum_{d\mid m}1\ll_{\eps_1}m^{\eps_1}$.
We first discard representations for which $p^2\mid A$ or $p^2\mid B$
for some prime $p>z$. For fixed $p_1\in I$, let
$m=N-p_1^2\asymp N$. As in \cite[(2.10)]{SSZ}, writing $A=jp^2$ gives
\[
\begin{aligned}
 &\sum_{z<p\le m^{1/4}}
   \#\{(u,A,B)\in\Z_{>0}^3:
       u^2+A^2+B^2=m,\ p^2\mid A\}\\
 &\qquad\le
   \sum_{z<p\le m^{1/4}}\ \sum_{\substack{j\ge1\\j^2p^4<m}}
       r_2(m-j^2p^4)
 \ll_{\eps_1} m^{1/2+\eps_1}\sum_{p>z}p^{-2}
 \ll_{\eps_1}\frac{m^{1/2+\eps_1}}z .
\end{aligned}
\]
The same bound holds with $A$ and $B$ interchanged. Summing over
$p_1\in I$, these exclusions remove
$O_{\eps_1}(N^{1-\alpha+\eps_1})$ representations.

Next discard the representations with $(p_1p_2,AB)>1$.
If $p_1\mid A$, write $A=jp_1$. Since $p_1\ge X/4$ and $A<X$,
we have $1\le j\le4$, and the number of such representations is at most
\[
 \sum_{1\le j\le4}\ \sum_{\substack{p_1\in I\\(1+j^2)p_1^2<N}}
       r_2\bigl(N-(1+j^2)p_1^2\bigr)
 \ll_{\eps_1} XN^{\eps_1}.
\]
The same bound holds for $p_1\mid B$, $p_2\mid A$ and $p_2\mid B$.
Since $\mathcal Y=N^{1-o(1)}$ and $\eps_1<\alpha/2$, the
two exclusions remove $o(\mathcal Y)$ of the chosen prime pairs.
Hence at least $\tfrac12c_*\mathcal Y-o(\mathcal Y)>0$ pairs remain.
For each remaining representation, $p_1p_2AB$ is squarefree.
Finally, $A,B<N^{1/2}$ and $P^-(AB)>N^\alpha$ imply
\[
 \Omega(A),\Omega(B)<\frac1{2\alpha},
\]
which proves the theorem.
\end{proof}

\section{Prime pairs in residue classes}\label{sec:ap}

We begin with a local count that will be used to prove
$\mathcal C\ne\emptyset$ and to estimate the sieve density $g(p)$.

\begin{lemma}\label{lem:unit-solutions}
Let $p$ be an odd prime and $n\in\Z$. 
\[
 \nu_p(n)=\#\{(u,v)\in(\Z_p^*)^2:u^2+v^2\equiv n\pmod p\}.
\]
Then
\begin{equation}\label{eq:unit-solutions}
 \nu_p(n)=
 \begin{cases}
 p-\chi_4(p)-2\bigl(1+(\frac{n}{p})\bigr),&p\nmid n,\\
 (p-1)(1+\chi_4(p)),&p\mid n.
 \end{cases}
\end{equation}
\end{lemma}

\begin{proof}
Let $\chi(a)=(\frac{a}{p})$ be the Legendre symbol. Suppose first that
$p\nmid n$. Counting the $p-1$ solutions of $(u-v)(u+v)=n$ gives
\[
 p+\sum_{u\bmod p}\chi(u^2-n)=p-1.
\]
Thus $\sum_{u\bmod p}\chi(n-u^2)=-\chi(-1)$, and
\[
 \#\{(u,v)\in\Z_p^2:u^2+v^2=n\}
 =p+\sum_{u\bmod p}\chi(n-u^2)=p-\chi(-1).
\]
Of these solutions, $1+\chi(n)$ have $u=0$ and $1+\chi(n)$ have $v=0$.
The two sets are disjoint since $p\nmid n$.

If $p\mid n$, fix $u\in\Z_p^*$. Then $(v/u)^2\equiv-1\pmod p$,
so there are $1+\chi(-1)$ choices for $v$, all nonzero.
Since $\chi(-1)=\chi_4(p)$, this proves \eqref{eq:unit-solutions}.
\end{proof}

We record Weil's bound for quadratic character sums
\cite[Theorem~11.23]{IK}, which will be used in the proof of
Lemma~\ref{lem:C_0_size}.

\begin{lemma}\label{lem:weil-quadratic}
Let $p$ be an odd prime and $\chi=(\frac{\cdot}{p})$. If
$f\in\Z_p[X]$ is squarefree of degree $d\ge1$, then
\[
 \left|\sum_{v\bmod p}\chi(f(v))\right|\le(d-1)\sqrt p .
\]
\end{lemma}

\begin{lemma}\label{lem:C_0_size}
For all sufficiently large $N$, the sets $\mathcal C_0$ and
$\mathcal C$ are nonempty, and $|\mathcal C_0|\gg|\mathcal C|$.
The implied constant is absolute.
\end{lemma}

\begin{proof}
We first show that $\mathcal C\ne\emptyset$. For $p\mid W$, let
$\chi=(\frac{\cdot}{p})$ and let
\[
 A_p=\#\{(u,v)\in(\Z_p^*)^2:\chi(N-u^2-v^2)=-1\}.
\]
Let $c=N-u^2$. For $c\not\equiv0\pmod p$, among $v\in\Z_p^*$ there are
$1+\chi(c)$ roots of $c-v^2$ and $\nu_p(c)/2$ values for which
$\chi(c-v^2)=1$. Hence \eqref{eq:unit-solutions} gives
\[
 \#\{v\in\Z_p^*:\chi(c-v^2)=-1\}
 =p-2-\chi(c)-\frac{\nu_p(c)}2=\frac{p-2+\chi(-1)}{2}.
\]
For $c \equiv 0 \pmod p$, this number is $(p-1)(1-\chi(-1))/2$. Since $N-u^2=0$ has at
most two solutions in $\Z_p^*$, considering $\chi(-1)=1$ and $\chi(-1)=-1$ separately
gives
\[
 A_p\ge\frac{(p-1)(p-3)}2>0,\qquad A_p=\frac{p^2}2+O(p).
\]
For $r\mid H$, we have $r\nmid N$ and $\chi_4(r)=1$, so
\eqref{eq:unit-solutions} gives
\[
 \nu_r(N)=r-3-2\left(\frac Nr\right)\ge r-5>0.
\]
Each unit solution modulo $r$ has $r^2$ lifts modulo $r^2$. The congruence
$x^2+y^2\equiv N\pmod{r^2}$ imposes one nontrivial linear condition
on the two lifting parameters, so exactly $r$ of these lifts satisfy it.
The remaining $r^2-r$ lifts satisfy $r\parallel N-x^2-y^2$.
There is no further restriction at $2$ and $3$ beyond $(xy,6)=1$.
The Chinese remainder theorem therefore gives $\mathcal C\ne\emptyset$.

It remains to consider the case in which $\chi_*$ exists and
$f_*\le B_0^{100}$. Otherwise $\mathcal C_0=\mathcal C$.
Let $p$ be the largest prime factor of $f_*$. Then $p\to\infty$
as $N\to\infty$ through values for which this case occurs. Indeed, if $p$ were bounded, there would be only finitely
many possible primitive real characters, since the odd part of $f_*$
is squarefree and its $2$-part divides $8$. The nonvanishing of their
$L$-functions at $1$ excludes real zeros in
\eqref{eq:exceptional-region} for sufficiently large $N$.
Thus $p\ge5$, $p\mid W$ and $p\parallel M$ by \eqref{eq:modulus}. Write $m=M/p$ and let $\mathcal D$ be the image of $\mathcal C$ modulo $m$.
Fix $(a,b)\in\mathcal D$. Since $(m,p)=1$, reduction modulo $p$ gives
the bijection
\[
 \begin{gathered}
 \{(x_0,y_0)\bmod M:(x_0,y_0)\equiv(a,b)\pmod m\}
 \ \xrightarrow{\ \sim\ }\ \Z_p^2,\\
 (x_0,y_0)\longmapsto(u,v).
 \end{gathered}
\]
Write $\chi_*=\psi\chi$ on units modulo $M$, with $\psi$ a real character modulo $m$
and $\chi=(\frac{\cdot}{p})$. Then $\chi_*(x_0)=\psi(a)\chi(u)$ and
$\chi_*(y_0)=\psi(b)\chi(v)$. Let $e_1=-\psi(a)$, $e_2=-\psi(b)$
and $c_u=N-u^2$. The pair $(a,b)$ satisfies the defining conditions
of $\mathcal C$ away from $p$. At $p\mid W$, \eqref{eq:nonsquare}
requires $\chi(c_u-v^2)=-1$.
For $c_u\not\equiv0\pmod p$, the polynomials $c_u-v^2$ and
$v(c_u-v^2)$ are squarefree, of degrees $2$ and $3$. Since
$\sum_{v\bmod p}\chi(v)=0$, Lemma~\ref{lem:weil-quadratic} gives
\[
\begin{aligned}
 &\sum_{v\bmod p}(1+e_2\chi(v))(1-\chi(c_u-v^2))\\
 &\qquad=p-\sum_{v\bmod p}\chi(c_u-v^2)
   -e_2\sum_{v\bmod p}\chi(v(c_u-v^2))\\
 &\qquad=p+O(\sqrt p).
\end{aligned}
\]
There are at most two $u$ with $c_u\equiv0\pmod p$. Their contribution,
and the terms with $v(c_u-v^2)\equiv0\pmod p$, are together $O(p)$.
Thus
\[
\begin{aligned}
 K(a,b)&:=\#\{(x_0,y_0)\in\mathcal C_0:(x_0,y_0)\equiv(a,b)\pmod m\}\\
 &=\#\{(u,v)\in\Z_p^2:\chi(u)=e_1,\ \chi(v)=e_2,\ \chi(c_u-v^2)=-1\}\\
 &=\frac14\sum_{\substack{u\bmod p\\\chi(u)=e_1,\ p\nmid c_u}}
              \sum_{v\bmod p}(1+e_2\chi(v))(1-\chi(c_u-v^2))+O(p)\\
 &=\left(\frac p2+O(1)\right)\left(\frac p4+O(\sqrt p)\right)+O(p)
       =\frac{p^2}{8}+O(p^{3/2}).
\end{aligned}
\]
The corresponding fibre of $\mathcal C$ has size
$A_p=p^2/2+O(p)$. Summing over $\mathcal D$ therefore gives
\[
 |\mathcal C_0|=\sum_{(a,b)\in\mathcal D}K(a,b)
 =|\mathcal D|\bigl(p^2/8+O(p^{3/2})\bigr)
 =\bigl(\tfrac14+O(p^{-1/2})\bigr)|\mathcal C|.
\]
This proves the lemma.
\end{proof}

\begin{remark}
If we assume the bound for real zeros in \cite[Theorem~1]{OpenAI},
then, after decreasing $b$ if necessary, no exceptional zero occurs in
\eqref{eq:exceptional-region}. In this case we may take
$\mathcal C_0=\mathcal C$ and $J'=J$.
The proof of Theorem~\ref{thm:main} does not use this assumption.
\end{remark}

For $(p_1,p_2)\in I^2$ in a class of $\mathcal C$, we have
$N-p_1^2-p_2^2\equiv2\pmod{24}$. Together with \eqref{eq:exact},
this shows that the quotient by $2H$ is an integer coprime to $6H$.
It is also coprime to $W$ by \eqref{eq:nonsquare}. Since
$H\equiv1\pmod4$ and $p_1,p_2\in I$, we obtain
\begin{equation}\label{eq:tproperties}
 t=\frac{N-p_1^2-p_2^2}{2H}\asymp\frac NH,\qquad
 (t,M)=1,\qquad t\equiv1\pmod4 .
\end{equation}

We now estimate the local sieve factors.

By \eqref{eq:unit-solutions}, for $p\nmid M$ we have
$0\le g(p)\le2/(p-1)<1$ and
\[
 g(p)=
 \begin{cases}
  1/p+O(p^{-2}),&p\nmid N,\\
  (1+\chi_4(p))/(p-1),&p\mid N .
 \end{cases}
\]

We have $X_M\asymp N/(\varphi(M)^2L^2)$ since $J\le J'\le 2J$ and
$J\asymp X/\log X$.

By the bound $g(p)\le 2/(p-1)$ and Mertens' theorem,
\[
 V_3(N^{1/2-\eta})V_1(N^\delta)\gg L^{-O(1)}.
\]
Since $M=N^{o(1)}$ and $\mathcal Y\le X_M\ll N$, we deduce
from \eqref{eq:prime-scale} that, for fixed $\delta,\eta$,
\begin{equation}\label{eq:prime-scale-size}
 \mathcal Y=N^{1-o(1)}.
\end{equation}

We next prove a mean-square estimate for primes in arithmetic progressions,
which we will use to obtain a level of distribution for the conditions $d\mid t$.

For $q\ge1$ and $(a,q)=1$, write
$\pi_I(q,a)=\#\{p\in I:p\equiv a\pmod q\}$.
A star on a sum over residue classes restricts it to reduced classes.
\begin{lemma}\label{lem:ap-variance}
For fixed $0<\kappa<1$, let $Q=X^{1-\kappa}$ and write
\[
 E_q(a)=\pi_I(q,a)-\frac{J-\1_{f_*\mid q}\chi_*(a)J_*}{\varphi(q)},
 \qquad \Delta_q^2=\sum_{a\bmod q}^{*}|E_q(a)|^2.
\]
There is an absolute $c>0$ such that
\begin{equation}
 \sum_{q\le Q}\Delta_q^2\ll_\kappa X^2\exp(-c\sqrt{\log X}).
 \label{eq:ap-variance}
\end{equation}
\end{lemma}

\begin{proof}
We group the character sums by conductor and use the prime number
theorem for small conductors and the large sieve for the remaining
ones. For a primitive character $\chi$ of conductor $f$, let
\[
 \mathcal E(\chi)=\sum_{p\in I}\chi(p)
            -\1_{f=1}J+\1_{\chi=\chi_*}J_*.
\]
For large $X$, every prime in $I$ exceeds $Q$. Thus a character modulo
$q\le Q$ and its inducing primitive character agree on $I$.
Parseval's identity gives
\[
 \Delta_q^2=\frac1{\varphi(q)}\sum_{f\mid q}
   \sum_{\substack{\chi\bmod f\\\chi\ \mathrm{primitive}}}
          |\mathcal E(\chi)|^2.
\]
Here the exceptional term occurs only for $\chi=\chi_*$, since
$\chi_*$ is real. Summing over $q$ gives
\[
 \sum_{q\le Q}\Delta_q^2
 =\sum_{f\le Q}\left(\sum_{\substack{q\le Q\\f\mid q}}\frac1{\varphi(q)}\right)
   \sum_{\substack{\chi\bmod f\\\chi\ \mathrm{primitive}}}
          |\mathcal E(\chi)|^2,
\]
where
\[
 \sum_{\substack{q\le Q\\f\mid q}}\frac1{\varphi(q)}
 \le\frac1{\varphi(f)}\sum_{v\le Q/f}\frac1{\varphi(v)}
 \ll\frac{\log(2Q)}{\varphi(f)}.
\]

Take $R=\exp(c_1\sqrt{\log X})$, with $c_1>0$ sufficiently small.
For primitive $\chi$ of conductor $f\le R$, the prime number theorem
with the exceptional term gives
\[
 \mathcal E(\chi)\ll X\exp(-c_0\sqrt{\log X})
\]
for an absolute $c_0>0$. Indeed, use \eqref{eq:exceptional-region} with
$X$ fixed throughout $I$, and apply partial summation to the progression
formula \cite[Corollary~11.17]{MV}, \cite[(1.4)]{DF}. Summing its errors
against $\chi$ costs at most $\varphi(f)\le R$, which is absorbed by
choosing $c_1$ sufficiently small. Since there are at most $\varphi(f)$
primitive characters of conductor $f$, the contribution of $f\le R$ is
\[
 \ll X^2e^{-2c_0\sqrt{\log X}}\log(2Q)
      \sum_{f\le R}\frac1{\varphi(f)}
      \sum_{\substack{\chi\bmod f\\\chi\ \mathrm{primitive}}}1
 \ll X^2R\log(2Q)e^{-2c_0\sqrt{\log X}}.
\]

For $U<f\le2U$, the multiplicative large sieve \cite{LS}, applied to
the indicator of the primes in $I$, gives
\[
 \sum_{U<f\le2U}\frac1{\varphi(f)}
 \sum_{\substack{\chi\bmod f\\\chi\ \mathrm{primitive}}}
       \left|\sum_{p\in I}\chi(p)\right|^2
 \ll\frac{X}{U}(X+U^2)=\frac{X^2}{U}+XU.
\]
After summing dyadically over $R<f\le Q$ and inserting the conductor
weight, the contribution is $\ll(X^2/R+XQ)\log(2Q)$.
If $R<f_*\le Q$, the correction $J_*$ contributes at most
\[
 \frac{J_*^2\log(2Q)}{\varphi(f_*)}
 \ll\frac{X^2(\log(2Q))^2}{R}.
\]
Combining the two ranges, taking $c_1<c_0$, and using
$XQ=X^{2-\kappa}$, we obtain
\[
\begin{aligned}
 \sum_{q\le Q}\Delta_q^2
 &\ll X^2R\log(2Q)e^{-2c_0\sqrt{\log X}}
      +(X^2/R+XQ)(\log(2Q))^2\\
 &\ll_\kappa X^2e^{-c\sqrt{\log X}}
\end{aligned}
\]
for some absolute $c>0$.
\end{proof}

We now deduce the required level of distribution.

\begin{proposition}\label{prop:distribution}
For $(x_0,y_0)\in\mathcal C_0$ and squarefree $d$ coprime to $M$, define
$R_d$ by
\[
 \sum_{\substack{p_1,p_2\in I,\ (p_1,p_2)\equiv(x_0,y_0)\bmod M\\
                   d\mid (N-p_1^2-p_2^2)/(2H)}}1
   =\frac{(J')^2}{\varphi(M)^2}g(d)+R_d.
\]
Then, for fixed $0<\eps<1/2$ and $A>0$, uniformly in
$(x_0,y_0)\in\mathcal C_0$,
\[
 \sum_{\substack{d\le N^{1/2-\eps}\\(d,M)=1}}
         \mu^2(d)|R_d|
 \ll_{\eps,A}\frac{X^2}{M^2(\log X)^A}.
\]
\end{proposition}

\begin{proof}
We first express $R_d$ in terms of $\Delta_{Md}$, and then sum over $d$.
Let $D=N^{1/2-\eps}=X^{1-2\eps}$ and $Q=X^{1-\eps}$.
Since $\log M\ll w=o(\log X)$, we have $MD\le Q<X/4$ for large $X$.
Fix $(x_0,y_0)\in\mathcal C_0$ and squarefree $d\le D$ with $(d,M)=1$.
The integer $t=(N-p_1^2-p_2^2)/(2H)$ satisfies
\[
 d\mid t\quad\Longleftrightarrow\quad p_1^2+p_2^2\equiv N\pmod d,
\]
since $(d,2H)=1$. Let $q=Md$ and let $\mathcal A_d$ be the set of
pairs $(a,b)\bmod q$ satisfying
\[
 (ab,q)=1,\qquad (a,b)\equiv(x_0,y_0)\pmod M,\qquad
 a^2+b^2\equiv N\pmod d.
\]
Every prime in $I$ exceeds $q$, so grouping the prime pairs by their
residue classes gives
\[
 \sum_{\substack{p_1,p_2\in I\\(p_1,p_2)\equiv(x_0,y_0)\bmod M\\
                  d\mid (N-p_1^2-p_2^2)/(2H)}}1
 =\sum_{(a,b)\in\mathcal A_d}\pi_I(q,a)\pi_I(q,b).
\]

Use $E_q$ and $\Delta_q$ from Lemma~\ref{lem:ap-variance}, except when
$f_*>B_0^{100}$. In that case $J'=J$, and throughout this proof we set
$E_q(a)=\pi_I(q,a)-J/\varphi(q)$ and
$\Delta_q^2=\sum_{a\bmod q}^{*}|E_q(a)|^2$.
If $J'=J+J_*$, then $f_*\mid M$ and
$\chi_*(a)=\chi_*(b)=-1$ on $\mathcal A_d$. Thus, for
$(a,b)\in\mathcal A_d$, in every case we have
\[
 h_d=\frac{J'}{\varphi(Md)},\qquad
 \pi_I(q,a)=h_d+E_q(a),\qquad \pi_I(q,b)=h_d+E_q(b).
\]
By the Chinese remainder theorem,
\[
 |\mathcal A_d|=\prod_{p\mid d}\nu_p(N)=\varphi(d)^2g(d),\qquad
 h_d^2|\mathcal A_d|=\frac{(J')^2}{\varphi(M)^2}g(d).
\]
Expanding the product therefore gives
\begin{equation}\label{eq:pair-error}
 R_d=\sum_{(a,b)\in\mathcal A_d}
       \bigl(h_dE_q(a)+h_dE_q(b)+E_q(a)E_q(b)\bigr).
\end{equation}

Let $G_d=2^{\omega(d)}$, where $\omega(d)$ is the number of distinct
prime divisors of $d$. Each fixed $a\bmod p$ allows at most two
solutions of $b^2\equiv N-a^2\pmod p$. Hence
$|\mathcal A_d|\le\varphi(d)G_d\le dG_d$, and each fixed $a\bmod q$
occurs in at most $G_d$ pairs of $\mathcal A_d$. The same holds with
$a$ and $b$ interchanged. Consequently
\[
 \sum_{(a,b)\in\mathcal A_d}|E_q(a)|^2\le G_d\Delta_q^2,\qquad
 \sum_{(a,b)\in\mathcal A_d}|E_q(b)|^2\le G_d\Delta_q^2.
\]
Cauchy--Schwarz in \eqref{eq:pair-error} yields
\[
 |R_d|\le2h_dG_d\sqrt d\,\Delta_{Md}+G_d\Delta_{Md}^2
 \ll\frac{XG_d}{M\sqrt d}\,\Delta_{Md}+G_d\Delta_{Md}^2.
\]
Here $h_d\ll X/(Md)$ follows from $J'\ll X/\log X$ and
$q/\varphi(q)\ll\log(2q)\ll\log X$.

Let $S=\sum_{q\le Q}\Delta_q^2$.
If $\chi_*$ does not exist or $f_*\le B_0^{100}$, then
Lemma~\ref{lem:ap-variance} gives $S\ll_\eps X^2e^{-c\sqrt{\log X}}$.
If $f_*>B_0^{100}$, our error differs from that of the lemma by
$-\1_{f_*\mid q}\chi_*(a)J_*/\varphi(q)$. The sum of the squares
of this correction is
\[
 J_*^2\sum_{\substack{q\le Q\\f_*\mid q}}\frac1{\varphi(q)}
 \ll\frac{J_*^2\log(2Q)}{\varphi(f_*)}.
\]
Thus
\[
 S\ll_\eps X^2\left(e^{-c\sqrt{\log X}}
           +\frac{\log(2Q)}{\varphi(f_*)}\right)
 \ll_\eps X^2B_0^{-90},
\]
since $J_*\le J\ll X$, $\varphi(f_*)\gg f_*/\log\log(3f_*)$ and
$B_0^{100}<f_*\le T$.
In this case $M\le B_0$; in all other cases $M\le B_0^{101}$.
Using $\log B_0=o(\sqrt{\log X})$, we obtain in every case
\begin{equation}\label{eq:ap-total-error}
 \sum_{d\le D}\Delta_{Md}^2\le S
 \ll_\eps\frac{X^2}{M^2B_0^8}.
\end{equation}

We split the sum over $d$ according to the size of $G_d$.
For $G_d\le B_0$, Cauchy--Schwarz and \eqref{eq:ap-total-error} give
\[
 \begin{aligned}
 \sum_{\substack{d\le D,\ (d,M)=1\\G_d\le B_0}}\mu^2(d)|R_d|
 &\ll B_0S+\frac{XB_0}{M}
               \left(S\sum_{d\le D}\frac1d\right)^{1/2}\\
 &\ll_\eps\frac{X^2}{M^2}B_0^{-3}(\log X)^{1/2}.
 \end{aligned}
\]
For $G_d>B_0$, there are at most $dG_d$ pairs of classes, each containing
$O((X/(Md))^2)$ integer pairs. Since $h_d\ll X/(Md)$, the same bound
holds for the main term per pair of classes. Thus
$|R_d|\ll X^2G_d/(M^2d)$. Since
\[
 \sum_{\substack{d\le D\\G_d>B_0}}\frac{G_d}{d}
 \le\frac1{B_0}\sum_{d\le D}\frac{4^{\omega(d)}}d
 \ll\frac{(\log(2D))^4}{B_0},
\]
we conclude that
\[
 \begin{aligned}
 \sum_{\substack{d\le D,\ (d,M)=1\\\mu^2(d)=1}}|R_d|
 &\ll_\eps\frac{X^2}{M^2}
       \left(\frac{(\log X)^{1/2}}{B_0^3}
             +\frac{(\log(2D))^4}{B_0}\right)\\
 &\ll_{\eps,A}\frac{X^2}{M^2(\log X)^A},
 \end{aligned}
\]
as $B_0=\exp(10w)$ exceeds every fixed power of $\log X$.
All estimates are uniform in $(x_0,y_0)\in\mathcal C_0$.
\end{proof}

\section{Proof of Proposition~\ref{prop:primepairs}}\label{sec:switch}

Throughout this section, let $\tau=10^{-4}$ and suppose
$0<\eta<\tau/4$ and $0<\delta<\eta/3$. We will choose $\eta$, and then
$\delta$, sufficiently small below. Write
\[
 Y=N^\tau,\qquad z_1=N^\delta,\qquad
 z_3=N^{1/2-\eta},\qquad K=N^{2\eta}/H.
\]
Proposition~\ref{prop:distribution} gives a level $N^{1/2-\eps}$,
so we first sieve out the primes in $\mathcal P_3$ below $z_3$ and
those in $\mathcal P_1$ below $z_1$. We then remove the remaining
$\mathcal P_3$-factors by switching. The condition $t\equiv1\pmod4$
implies that such factors occur an even number of times, counted with
multiplicity. Since $z_3^3>t$, any remaining squarefree $t$ with such
a factor has the form $t=brr'$, with $b\le K$ and primes
$r<r'$ congruent to $3$ modulo $4$.
We first prepare a uniform upper bound for these terms.

For $p\nmid M$ set
\[
 \rho(p^j)=\rho(p)=\frac{(p-1)^2}{p}g(p)
 \qquad(j\ge1),
\]
and extend $\rho$ multiplicatively.
We shall use the following two standard estimates. The first counts
the lifts of the unit solutions modulo a prime.

\begin{lemma}\label{lem:hensel-lifting}
Let $p\nmid M$ be prime and let $1\le k\le j$ be integers. For each
solution $(u,v)\bmod p^k$ of $u^2+v^2\equiv N\pmod{p^k}$ with $p\nmid uv$,
\[
 \#\left\{(x,y)\bmod p^j:
 \begin{gathered}
   (x,y)\equiv(u,v)\pmod{p^k},\\
   x^2+y^2\equiv N\pmod{p^j}
 \end{gathered}\right\}=p^{j-k}.
\]
In particular, taking $k=1$ and summing over the $\nu_p(N)$ unit solutions modulo $p$ gives
\[
 \#\left\{(x,y)\bmod p^j:
 \begin{gathered}
   (xy,p)=1,\\
   x^2+y^2\equiv N\pmod{p^j}
 \end{gathered}\right\}
 =p^{j-1}\nu_p(N)=p^j\rho(p).
\]
\end{lemma}

\begin{proof}
Fix a unit solution $(u,v)\bmod p^k$. Each residue $y\bmod p^j$
with $y\equiv v\pmod{p^k}$ has a unique corresponding
$x\equiv u\pmod{p^k}$ satisfying $x^2\equiv N-y^2\pmod{p^j}$,
by Hensel's lemma, since $p\nmid2u$.
There are $p^{j-k}$ choices for $y$. The final assertion follows
on taking $k=1$ and summing over the $\nu_p(N)$ unit solutions modulo $p$.
\end{proof}

The next lemma is Weil's bound for Kloosterman sums
\cite[Corollary~11.12]{IK}.
\begin{lemma}\label{lem:kloosterman}
Let $r$ be a prime and let $a,b\in\Z$ with $(a,b)\not\equiv(0,0)\pmod r$.
Then
\[
 \left|\sum_{h\in\Z_r^*} e_r(ah+b\bar h)\right|\le 2\sqrt r,
\]
where $e_r(s)=\exp(2\pi i s/r)$ and $\bar h$ denotes the inverse of $h$ modulo $r$.
\end{lemma}

For the switched upper bound, let
\[
 B(Y)=\prod_{\substack{p<Y\\p\nmid M}}u_p,\qquad
 u_p=(1-1/p)^2(1-g(p)).
\]
Let $1\le b\le K$ have all its prime factors congruent to $1$ modulo $4$,
and let $r\in[z_3,X]$ be a prime with $r\equiv3\pmod4$,
$r\nmid N$ and $(br,M)=1$. For $(x_0,y_0)\in\mathcal C$, let
\[
 C_{x_0,y_0}(b,r)\coloneqq
 \sum_{\substack{p_1,p_2\in I\\
                 (p_1,p_2)\equiv(x_0,y_0)\bmod M\\
                 (p_1p_2,br)=1}}
 \ \sum_{\substack{p>Y\\p_1^2+p_2^2+2Hbrp=N}}1.
\]

\begin{lemma}\label{lem:swupper}
For $(x_0,y_0)\in\mathcal C$ we have
\begin{gather*}
 C_{x_0,y_0}(b,r)\ll\frac{N}{M^2} B(Y)\frac{\rho(r)}{rb}
 \prod_{p\mid b}\frac{\rho(p)}{(1-1/p)(1-g(p))}
 + |R_{x_0,y_0}(b,r)|,\\
 \max_{(x_0,y_0)\in\mathcal C}
 \sum_{\substack{1\le b\le K\\p\mid b\,\Rightarrow\,p\equiv1\bmod 4}}
 \ \sum_{\substack{z_3\le r\le X,\ r\equiv3\bmod 4\\r\nmid N,\ (br,M)=1}}
 |R_{x_0,y_0}(b,r)|\ll N^{4/5}.
\end{gather*}
\end{lemma}

\begin{proof}
Fix $(x_0,y_0)\in\mathcal C$. We apply an upper-bound sieve to the
three prime variables in the definition of $C_{x_0,y_0}(b,r)$. Let
\[
 P=P_1(Y)P_3(Y),\qquad D_0=Y^{100}=N^{1/100},
\]
and, for $(x,y)\equiv(x_0,y_0)\pmod M$, write
$t=(N-x^2-y^2)/(2H)$. Let
\[
 \mathcal A=\{(x,y)\in(I\cap\Z)^2:
 (x,y)\equiv(x_0,y_0)\pmod M,\ br\mid t,\ (xy,br)=1\}.
\]
For $(x,y)\in\mathcal A$, set $U(x,y)=xy\,t/(br)$, and for $d\mid P$ let
\[
 A_d=\#\{(x,y)\in\mathcal A:d\mid U(x,y)\}.
\]
All three primes counted by $C_{x_0,y_0}(b,r)$ exceed $Y$. Hence
\[
 C_{x_0,y_0}(b,r)
 \le\#\{(x,y)\in\mathcal A:(U(x,y),P)=1\}.
\]

By Lemma~\ref{lem:hensel-lifting} and the Chinese remainder theorem,
there are $br\,\rho(b)\rho(r)$ unit solutions modulo $br$. The density
of the conditions defining $\mathcal A$ therefore gives the main term
\[
 B_{b,r}=\frac{|I|^2}{M^2}\frac{\rho(b)\rho(r)}{br}.
\]
If $\rho(b)\rho(r)=0$, then $\mathcal A$ is empty and the lemma is
immediate. Otherwise, for $p\mid P$ let $h(p)$ be the local density
of $p\mid U$ among these solutions. If $p\nmid b$, then
$p\nmid2Hbr$ since $r>Y$. The condition $p\nmid U$
requires $p\nmid xy$ and $x^2+y^2\not\equiv N\pmod p$, so
\[
 1-h(p)=\frac{(p-1)^2-\nu_p(N)}{p^2}=u_p.
\]
If $p^k\parallel b$, Lemma~\ref{lem:hensel-lifting} shows that exactly
$p$ of the $p^2$ lifts modulo $p^{k+1}$ satisfy
$x^2+y^2\equiv N\pmod{p^{k+1}}$. Thus $h(p)=1/p$ for $p\mid b$.
Extend $h$ multiplicatively and write
\[
 A_d=B_{b,r}h(d)+E_d(b,r).
\]
We have $h(p)\le5/p$. Mertens' theorem gives the sieve condition of
dimension at most $5$, and the upper-bound sieve \cite{FI}, at level
$D_0=Y^{100}$ and with weights bounded in absolute value by $1$, yields
\[
 C_{x_0,y_0}(b,r)\ll B_{b,r}\prod_{p\mid P}(1-h(p))
       +\sum_{\substack{d\mid P\\d\le D_0}}|E_d(b,r)|.
\]
Since $b\le K<Y$, the main term is
\[
 B_{b,r}\prod_{p\mid P}(1-h(p))
 =\frac{|I|^2}{M^2}B(Y)\frac{\rho(r)}{rb}
     \prod_{p\mid b}\frac{\rho(p)}{(1-1/p)(1-g(p))}.
\]
We take
\[
 R_{x_0,y_0}(b,r)=\sum_{\substack{d\mid P\\d\le D_0}}|E_d(b,r)|.
\]
This proves the first assertion, since $|I|^2\ll N$.

To estimate $E_d(b,r)$, we fix the residue classes modulo $Mbd$
and use Lemma~\ref{lem:kloosterman} to count all solutions modulo $r$
together. The conditions at $b$ and $d$ are
\[
 (xy,b)=1,\qquad b\mid N-x^2-y^2,\qquad bd\mid xy(N-x^2-y^2).
\]
Indeed, $xy(N-x^2-y^2)/b=2HrU$ and $(2Hr,d)=1$.
The $b\rho(b)$ unit solutions modulo $b$ have $d^2$ lifts modulo $bd$,
and a proportion $h(d)$ satisfy the last condition. Together with
the prescribed class modulo $M$, these give
$b\rho(b)d^2h(d)$ pairs of classes modulo $T=Mbd$.

Fix one such pair $(a,a')\bmod T$, and let
\[
 \mathcal V_r=\{(u,v)\in\Z_r^2:u^2+v^2\equiv N\pmod r,\ uv\not\equiv0\pmod r\},
\]
\[
 S_r(m,n)=\sum_{(u,v)\in\mathcal V_r}e_r(mu+nv),\qquad
 F_a(m)=\sum_{\substack{x\in I\cap\Z\\x\equiv a\bmod T}}e_r(-mx).
\]
By orthogonality, the number of solutions in this pair of classes is
\[
 \frac1{r^2}\sum_{m,n\bmod r}S_r(m,n)F_a(m)F_{a'}(n).
\]
The zero frequency contributes
\[
 \left(\frac{|I|}{T}\right)^2\frac{\rho(r)}r
 +O\left(\frac{1+X/T}{r}\right),
\]
since $S_r(0,0)=r\rho(r)$ and $F_a(0)=|I|/T+O(1)$. Summing its
main term over the classes modulo $T$ gives
\[
 b\rho(b)d^2h(d)\left(\frac{|I|}{Mbd}\right)^2\frac{\rho(r)}r
 =B_{b,r}h(d).
\]

For $(m,n)\ne(0,0)\bmod r$, quadratic Gauss summation gives
\[
 S_r(m,n)=\left(\frac{-1}{r}\right)
   \sum_{h\in\Z_r^*}e_r\bigl(-Nh-\bar 4(m^2+n^2)\bar h\bigr)
 -\sum_{\substack{s\bmod r\\s^2\equiv N\bmod r}}
     \bigl(e_r(ms)+e_r(ns)\bigr).
\]
The second sum removes the solutions with $uv=0$. Since $r\nmid N$,
Lemma~\ref{lem:kloosterman} gives
\[
 |S_r(m,n)|\le2\sqrt r+4.
\]
Also $(T,r)=1$, so a geometric-progression estimate gives
\[
 \sum_{m=1}^{r-1}|F_a(m)|
 \ll\sum_{1\le j\le r/2}\frac rj\ll r\log(2r).
\]
The frequencies with both coordinates nonzero contribute
$O(\sqrt r\log^2(2r))$ per pair of classes; those with one coordinate
zero contribute $O((1+X/T)\log(2r)/\sqrt r)$. Including the error from
the zero frequency and summing over at most $(bd)^2$ class pairs, we obtain
\[
 \begin{aligned}
 |E_d(b,r)|
 &\ll (bd)^2\left(\sqrt r\log^2(2r)
       +\frac{1+X/T}{\sqrt r}\log(2r)\right)\\
 &\ll_\eps (bd)^2N^{1/4+\eta+\eps},
 \end{aligned}
\]
where we used $\sqrt r\le N^{1/4}$ and $X/r\le N^\eta$.
Consequently, on taking $\eps=1/100$,
\[
 \begin{aligned}
 &\sum_{\substack{b\le K\\p\mid b\,\Rightarrow\,p\equiv1\bmod4}}
 \ \sum_{\substack{z_3\le r\le X,\ r\equiv3\bmod4\\r\nmid N,\ (br,M)=1}}
 |R_{x_0,y_0}(b,r)|\\
 &\qquad\ll X\left(\sum_{b\le K}b^2\right)
       \left(\sum_{d\le D_0}d^2\right)N^{1/4+\eta+1/100}\\
 &\qquad\ll X K^3D_0^3N^{1/4+\eta+1/100}\ll N^{4/5}.
 \end{aligned}
\]
Here $3/4+7\eta+4/100<4/5$. The estimates are uniform in
$(x_0,y_0)\in\mathcal C$, as required.
\end{proof}

For the lower bound for prime pairs, we combine a half-dimensional
sieve over $\mathcal P_3$ with the fundamental lemma over $\mathcal P_1$.
We record the weights in the following form.

\begin{lemma}\label{lem:sieve-weights}
Let $P_j$ and $V_j$ be as in \eqref{eq:localg}. Let $z_1,z_3\ge2$, and
suppose that the levels $D_1,D_3$ satisfy
\[
 1<u=\frac{\log D_3}{\log z_3}<2,\qquad v=\frac{\log D_1}{\log z_1}>1.
\]
For $j=1,3$ there are weights $\lambda_{j,d}^\pm$, supported on
$d\mid P_j(z_j)$ with $d\le D_j$, such that
$\lambda_{j,1}^\pm=1$ and $|\lambda_{j,d}^\pm|\le1$. For every
positive integer $t$ they satisfy
\[
 \Lambda_j^-(t)\le \1_{(t,P_j(z_j))=1}\le\Lambda_j^+(t),\qquad
 \Lambda_j^\pm(t)=\sum_{d\mid(t,P_j(z_j))}\lambda_{j,d}^\pm .
\]
Let $H_j^\pm=V_j(z_j)^{-1}\sum_{d\mid P_j(z_j)}\lambda_{j,d}^\pm g(d)$.
Then $H_j^-\le1\le H_j^+$ and
\begin{align*}
 H_3^+&\le 2+O((\log D_3)^{-1/6}),&
 H_3^-&\ge \tfrac12\sqrt{u-1}-O((\log D_3)^{-1/6}),\\
 H_1^\pm&=1+O(e^{-v}).
\end{align*}
The implied constants are absolute.
\end{lemma}

\begin{proof}
For $p\in\mathcal P_3$ we have $g(p)\le p^{-1}+O(p^{-2})$,
whereas $g(p)\le2p^{-1}+O(p^{-2})$ for $p\in\mathcal P_1$.
Mertens' theorem in the two residue classes modulo $4$ therefore gives
\[
 \prod_{\substack{y\le p<z\\p\in\mathcal P_j}}(1-g(p))^{-1}
 \le\left(\frac{\log z}{\log y}\right)^{\kappa_j}
       \left(1+\frac{C}{\log y}\right),\qquad
 \kappa_3=\tfrac12,\quad\kappa_1=1,
\]
for $2\le y<z$, with an absolute $C$. For $j=3$ the result follows
from Friedlander and Iwaniec \cite[(B.1)--(B.2)]{FIHyp}; for $j=1$ it
follows from the fundamental lemma \cite[Lemma~6.3]{IK}.
\end{proof}

\begin{proof}[Proof of Proposition~\ref{prop:primepairs}]
Fix $(x_0,y_0)\in\mathcal C_0$. For
$t=(N-p_1^2-p_2^2)/(2H)$, let $\mathcal S$ be the set of prime pairs
\[
 \mathcal S=\{(p_1,p_2)\in I^2:
 (p_1,p_2)\equiv(x_0,y_0)\pmod M,\ (t,P_1(z_1)P_3(z_3))=1\}.
\]
Take
\[
 D_3=N^{1/2-\eta/2},\qquad D_1=N^{\eta/3},\qquad
 D_3D_1=N^{1/2-\eta/6}.
\]
With all the weights evaluated at $t$, the vector-sieve inequality is
\[
 \1_{(t,P_3(z_3))=1}\1_{(t,P_1(z_1))=1}
 \ge \Lambda_3^-\Lambda_1^++\Lambda_3^+\Lambda_1^-
          -\Lambda_3^+\Lambda_1^+.
\]
The prime factors of $d_1$ and $d_3$ belong to disjoint sets. Thus
Proposition~\ref{prop:distribution}, with $\eps=\eta/6$, gives
\[
 |\mathcal S|\ge\mathcal Y
 \bigl(H_3^-H_1^++H_3^+H_1^--H_3^+H_1^+\bigr)+o(\mathcal Y).
\]
We have $u-1=\eta/(1-2\eta)$ and $v=\eta/(3\delta)$. For sufficiently
large $N$, Lemma~\ref{lem:sieve-weights} gives $H_3^->0$ and
\[
 H_3^-H_1^+-H_3^+(H_1^+-H_1^-)
 \ge\tfrac12\sqrt{\frac{\eta}{1-2\eta}}
       -C e^{-\eta/(3\delta)}-o(1).
\]
Choosing $\delta$ sufficiently small in terms of $\eta$, we obtain
\begin{equation}\label{eq:w-initial}
 |\mathcal S|\ge c_1\sqrt\eta\,\mathcal Y
\end{equation}
with $c_1>0$ absolute.

We next remove the pairs with $\mu^2(t)=0$, with $p_1=p_2$, or with
$(p_1p_2,t)>1$. Since $z_1<z_3$ and $(t,M)=1$, every prime divisor
of $t$ is at least $z_1$. Each $t$ occurs at most
$r_2(N-2Ht)\ll_\eps N^\eps$ times.
The first exclusion therefore costs
\[
 \ll_\eps N^\eps\sum_{p\ge z_1}\frac{N}{2Hp^2}
 \ll_\eps\frac{N^{1+\eps}}{Hz_1}.
\]
The pairs with $p_1=p_2$ cost $O(X)$. If $p_1\mid t$, then
$p_2^2\equiv N\pmod{p_1}$, which has $O(1)$ solutions $p_2\in I$
for each $p_1\in I$. By symmetry, the last exclusion also costs $O(X)$.
Taking $\eps<\delta/2$, the total loss is $o(\mathcal Y)$.

For the remaining pairs, $t$ is squarefree. Since $z_3^3>t$ and
$t\equiv1\pmod4$, any $t$ with a prime divisor in $\mathcal P_3$
has the form $t=brr'$, where $r<r'$ are primes congruent to $3$ modulo $4$.
Following Greaves \cite[(3.1)--(3.2), Lemma~9]{Greaves}, we sum first over
$b$ and $r$. We have
\[
 z_3\le r<\sqrt t<X,\qquad
 b=\frac{t}{rr'}\le\frac{N}{2Hz_3^2}\le K,\qquad
 p\mid b\ \Longrightarrow\ p\in\mathcal P_1\cap[z_1,K].
\]
Also $r\nmid N$, since otherwise $(p_1/p_2)^2\equiv-1\pmod r$,
contrary to $r\equiv3\pmod4$.
The remaining prime
$r'=(N-p_1^2-p_2^2)/(2Hbr)$ exceeds $Y$, so each pair is counted by
$C_{x_0,y_0}(b,r)$. Lemma~\ref{lem:swupper} gives
\begin{multline*}
 \sum_{\substack{b\le K,\ (b,M)=1\\
         p\mid b\ \Rightarrow\ p\in\mathcal P_1\cap[z_1,K]}}
 \ \sum_{\substack{z_3\le r\le X\\ r\equiv3\ (4),\ r\nmid MN}}
 C_{x_0,y_0}(b,r)\\
 \ll \frac{N}{M^2} B(Y)
 \sum_{\substack{z_3\le r\le X\\r\equiv3\ (4),\ r\nmid MN}}
          \frac{\rho(r)}{r}\\
 {}\times\prod_{\substack{z_1\le p\le K\\p\equiv1\ (4),\ p\nmid M}}
 \left(1+\frac{\rho(p)}
 {(p-1)(1-1/p)(1-g(p))}\right)+N^{4/5}.
\end{multline*}
Here we bounded the sum over $b$ by the Euler product over all powers
of its possible prime divisors. For each of these primes,
\[
 (1-g(p))\left(1+
 \frac{\rho(p)}{(p-1)(1-1/p)(1-g(p))}\right)=1.
\]
Thus the corresponding factors of $B(Y)$ cancel.

The remaining primes in $\mathcal P_1\cap(K,Y)$ give
\[
 V_1(z_1)\prod_{\substack{K<p<Y\\p\in\mathcal P_1}}(1-g(p))
 \ll V_1(z_1)\left(\frac{\log(2K)}{\log Y}\right)^{1/2}
 \ll_\tau\sqrt\eta\,V_1(z_1).
\]
Indeed, $z_1<K<Y$, all prime divisors of $M$ are below $K$, and
$g(p)\ge1/p-C/p^2$ for $p\in\mathcal P_1$. We may therefore use
Mertens' theorem modulo $4$. Similarly,
$V_3(Y)\ll_\tau V_3(z_3)$, while
\[
 \frac{N}{M^2}\prod_{\substack{p<Y\\p\nmid M}}(1-1/p)^2
 \ll\frac{N}{\varphi(M)^2(\log Y)^2}\ll_\tau X_M.
\]
Finally, $\rho(r)\ll1$, and for fixed $\eta$,
\[
 \sum_{\substack{z_3\le r\le X\\r\equiv3\ (4),\ r\nmid MN}}
       \frac{\rho(r)}r
 \ll\sum_{z_3\le p\le X}\frac1p
 =-\log(1-2\eta)+o(1)\ll\eta.
\]
It follows that the pairs with a prime divisor of $t$ in
$\mathcal P_3$ contribute at most
\[
 C_\tau\eta^{3/2}\mathcal Y+O(N^{4/5}).
\]
Since $\mathcal Y=N^{1-o(1)}$, the last error is $o(\mathcal Y)$.
Subtracting these pairs and the earlier exclusions from
\eqref{eq:w-initial}, we obtain at least
\[
 \bigl(c_1\sqrt\eta-C_\tau\eta^{3/2}-o(1)\bigr)\mathcal Y
\]
pairs satisfying \eqref{eq:candidate-pairs}. Choose $\eta$ so that
$C_\tau\eta<c_1/2$, and then choose $\delta$ as above.
For sufficiently large $N$, the last expression is at least
$\tfrac14c_1\sqrt\eta\,\mathcal Y$, uniformly in $(x_0,y_0)\in\mathcal C_0$.
This proves \eqref{eq:prescribed-rough-lower}.
\end{proof}

\section{Lattice points with local conditions}\label{sec:lattice}

To bound the number of points with $Z=0$ in the sets $\mathcal T_\xi$,
we estimate the first two moments of $Z$ on a larger set of integer points.
For $\mathbf v=(x,y,a,b)\in\Z^4$, let
\begin{equation}\label{eq:form}
 t=a^2+b^2,\qquad F(\mathbf v)=x^2+y^2+2H(a^2+b^2).
\end{equation}
For $z=N^\alpha$, let
\[
 \mathcal B=\{\mathbf v\in\Z^4:F(\mathbf v)=N,\ (x,y)\bmod M\in\mathcal C,\
           xyt\ne0,\ P^-(|xy|t)>z\}.
\]
For fixed $0<\alpha<\delta$ and large $N$, the sets $\mathcal T_\xi$ are
disjoint subsets of $\mathcal B$. Indeed, the first two coordinates
are primes at least $X/4>z$, and every prime divisor of $t$ is at least
$N^\delta>z$. On $\mathcal B$, taking norms in \eqref{eq:rot} gives
$A_\gamma^2+B_\gamma^2=N-x^2-y^2$.

For $\mathcal J\subseteq\Gamma$, let
\begin{equation}\label{eq:lattice-product}
 P_{\mathcal J}(\mathbf v)\coloneqq
 xy(a^2+b^2)\prod_{\gamma\in\mathcal J} A_\gamma(a,b)B_\gamma(a,b).
\end{equation}
Let
\[
 S(\mathcal J)=\#\{\mathbf v\in\mathcal B:
        p\nmid P_{\mathcal J}(\mathbf v)\ \text{for every prime }p\le z\}.
\]
For $\mathcal J=\emptyset$ we have $P_{\emptyset}(\mathbf v)=xyt$ and
$S(\emptyset)=|\mathcal B|$.
For $\mathbf v\in\mathcal B$, let $I_\gamma(\mathbf v)$ be $1$ if
$p\nmid A_\gamma(a,b)B_\gamma(a,b)$ for every prime $p\le z$, and $0$ otherwise.
Since $Z(\mathbf v)=\sum_{\gamma\in\Gamma}I_\gamma(\mathbf v)$, we have
\begin{equation}\label{eq:lattice-moments}
\begin{aligned}
 \sum_{\mathbf v\in\mathcal B}Z(\mathbf v)
 &=\sum_{\gamma\in\Gamma}S(\{\gamma\}),\\
 \sum_{\mathbf v\in\mathcal B}Z(\mathbf v)(Z(\mathbf v)-1)
 &=\sum_{\substack{\gamma,\gamma'\in\Gamma\\\gamma\ne\gamma'}}
      S(\{\gamma,\gamma'\}).
\end{aligned}
\end{equation}
We therefore need estimates for $S(\mathcal J)$ with $|\mathcal J|\le2$.

We first note that
\[
 (A_\gamma B_\gamma,M)=1
 \qquad(\gamma\in\Gamma)
\]
on every integral solution of $F(\mathbf v)=N$ with
$(x,y)\bmod M\in\mathcal C$. Indeed,
$A_\gamma^2+B_\gamma^2=2Ht$ is a nonsquare modulo $p\mid W$, and is
$2$ modulo both $8$ and $3$. For $r\mid H$, the image of
$(1+i)\gamma(a+ib)$ in $\Z_r\times\Z_r$ has exactly one zero component,
since $r\nmid t$. Hence neither $A_\gamma$ nor $B_\gamma$ vanishes modulo $r$.

Let $\mathcal O_p$ denote the ring of $p$-adic integers. For a local condition $\mathcal U$ on the four coordinates, write
\begin{align*}
 \sigma_p(n;\mathcal U)&=\lim_{e\to\infty}p^{-3e}
 \#\{\mathbf v\bmod p^e: F(\mathbf v)\equiv n\pmod{p^e},\ \mathbf v\in\mathcal U\},\\
 \sigma_p(n)&=\sigma_p(n;\mathcal O_p^4).
\end{align*}
Let $\sigma_\infty(N)$ be the real density, and let $\mathcal U_p$
denote the condition from $\mathcal C$ at $p\mid M$. Let
\begin{align*}
 \mathcal X&=\sigma_\infty(N)\prod_{p\mid M}\sigma_p(N;\mathcal U_p)\prod_{p\nmid M}\sigma_p(N),\\
 \mathcal M(\mathcal J)&=\mathcal X\prod_{\substack{p\le z\\p\nmid M}}(1-h_{\mathcal J}(p)),\qquad
 h_{\mathcal J}(p)=\frac{\sigma_p(N;p\mid P_{\mathcal J})}{\sigma_p(N)}\quad(p\nmid M).
\end{align*}
Since $P_{\emptyset}=xyt$, the sieve main term for $S(\emptyset)=|\mathcal B|$ is
\[
 \mathcal M(\emptyset)=\mathcal X
 \prod_{\substack{p\le z\\p\nmid M}}
 \frac{\sigma_p(N;p\nmid xyt)}{\sigma_p(N)}.
\]

We first compute the sieve main term for $|\mathcal B|$. This will
also give a lower bound for $\mathcal X$ in the lattice estimates below.

\begin{lemma}\label{lem:mass}
Uniformly in the indicated choices of $H,W$, for all sufficiently large $N$ in terms of fixed $\alpha$,
\[
 \mathcal M(\emptyset)\asymp\frac{|\mathcal C|N}{\varphi(M)^2(\log z)^2}
      \prod_{\substack{p\le z\\p\nmid M}}(1-g(p)).
\]
The comparison constants are absolute.
\end{lemma}

\begin{proof}
Fix an admissible pair $(x_0,y_0)\bmod M$ and let $m_p=v_p(M)$.
For every lift $x,y$ of this pair,
\[
 u=\frac{N-x^2-y^2}{2H}
\]
is a unit at each $p\mid M$. For odd $p\mid M$, the equation
$a^2+b^2=u$ has $p-\chi_4(p)$ nonsingular solutions modulo $p$.
Its binary norm density is therefore $1-\chi_4(p)/p$.

At $2$, we have $u\equiv1\pmod4$. For $e\ge3$, there are two choices
for which coordinate is even, $2^{e-2}$ residues for it whose square
is $u-1\pmod8$, and four square roots for the odd coordinate. Thus
\[
 \#\{(a,b)\bmod2^e:a^2+b^2\equiv u\pmod{2^e}\}
 =2\cdot2^{e-2}\cdot4=2^{e+1},
\]
and the binary norm density is $2$.

Fixing $x,y$ contributes $p^{-2m_p}$, and the factor $2H$ in $F$
contributes $p^{v_p(2H)}$. The density of the fixed pair is therefore
\[
 \begin{cases}
 p^{-2m_p}p^{v_p(H)}(1-\chi_4(p)/p),& 2<p\mid M,\\
 4\cdot 2^{-2m_2},&p=2.
 \end{cases}
\]
For $p\le z$ with $p\nmid M$, there are $(p-1)^2(1-g(p))$ unit pairs
with $x^2+y^2\ne N\pmod p$, and $p-\chi_4(p)$ choices of $(a,b)$ for
each pair. All solutions lift nonsingularly, so
\[
 \sigma_p(N;p\nmid xyt)=(1-1/p)^2(1-g(p))(1-\chi_4(p)/p).
\]
For $p\nmid M$, the form $F$ is nondegenerate with square determinant
modulo $p$. Counting solutions modulo $p$ and lifting gives, for $n\ge1$,
\[
 \sigma_p(n)=
 \begin{cases}
  1-p^{-2},&p\nmid n,\\
  c_p,&p\parallel n,\\
  c_p+p^{-2}\sigma_p(n/p^2),&p^2\mid n,
 \end{cases}
 \qquad c_p=\frac{p^3+p^2-p-1}{p^3}.
\]
Only the origin contributes to the recursive term. The recurrence gives
$\sigma_p(n)\ll1$ uniformly in $v_p(n)$, so this term is $O(p^{-2})$.
In particular, $\prod_{p\nmid M}\sigma_p(N)\gg1$.

Every prime divisor of $M$ is below $z$ for large $N$. Moreover,
\[
 \sum_{\substack{p>z\\p\mid N}}\frac1p\le\frac{L}{z\log z}=o(1),
 \qquad \sum_{p>z}\frac1{p^2}=o(1),
\]
so the unrestricted local factors above $z$ have product $1+o(1)$.
Finally, with $H$ held fixed,
\[
 \sigma_\infty(N)=\frac{d}{dN}\left(\frac{\pi^2N^2}{4H}\right)
 =\frac{\pi^2N}{2H}.
\]
Each pair in $\mathcal C$ contributes the same density. Multiplying
these factors and using $\prod_{p\mid M}p^{v_p(H)}=H$, we obtain
\[
 \mathcal M(\emptyset)=(2\pi^2+o(1))\frac{|\mathcal C|N}{M^2}
 \prod_{2<p\le z}(1-\chi_4(p)/p)
 \prod_{\substack{p\le z\\p\nmid M}}(1-1/p)^2(1-g(p)).
\]
The first product tends to $1/L(1,\chi_4)>0$. For the second, Mertens' theorem gives
\[
 M^{-2}\prod_{\substack{p\le z\\p\nmid M}}(1-1/p)^2
 =\varphi(M)^{-2}\prod_{p\le z}(1-1/p)^2
 \asymp\frac1{\varphi(M)^2(\log z)^2}.\qedhere
\]
\end{proof}

We shall use the following consequence of Waibel's estimate
\cite[Lemma~15]{Waibel} to bound the errors in the lattice counts.

\begin{lemma}\label{lem:waibel-four}
Let $Q$ be a positive definite integral symmetric matrix of rank four
with even diagonal entries. Suppose that
$q(\mathbf u)=\tfrac12\mathbf u^{\mathsf T}Q\mathbf u$ is primitive.
Let $L_Q$ be the least positive integer such that $L_QQ^{-1}$ is integral
with even diagonal entries. Write
\[
 r(q,n)=\#\{\mathbf u\in\Z^4:q(\mathbf u)=n\},
\]
and let $r(\operatorname{gen}q,n)$ denote its genus average. For every
$\eps>0$, uniformly in $Q$ and $n\ge1$, we have
\[
 |r(q,n)-r(\operatorname{gen}q,n)|
 \ll_\eps n^{1/2+\eps}L_Q^{3/2+\eps}.
\]
\end{lemma}

\begin{proof}
In \cite[Lemma~15]{Waibel}, the last minimum is at most $L_Q^{1/2}$,
and the denominators involving $Q$ are at least $1$. Hence
\[
 |r(q,n)-r(\operatorname{gen}q,n)|
 \ll_\eps n^{1/2}(L_Q+L_Q^{1/2})L_Q^{1/2}(nL_Q)^\eps
 \ll_\eps n^{1/2+\eps}L_Q^{3/2+\eps}.\qedhere
\]
\end{proof}

We now estimate $S(\mathcal J)$ uniformly for $|\mathcal J|\le2$.
We first count solutions with divisibility conditions using
Lemma~\ref{lem:waibel-four}, and then apply the fundamental lemma.

\begin{lemma}\label{lem:latticesieve}
There is an absolute $\tau_0>0$ such that, for fixed $\alpha>0$ with
$s_0=\tau_0/\alpha$ sufficiently large, we have uniformly for
$\mathcal J\subseteq\Gamma$ with $|\mathcal J|\le2$
\[
 S(\mathcal J)=\mathcal M(\mathcal J)\bigl(1+O(E)+o(1)\bigr),\qquad E=s_0^{-s_0/2}.
\]
The constant in $O(E)$ is absolute.
\end{lemma}

\begin{proof}
Fix $\mathcal J$ and write the factors in \eqref{eq:lattice-product} as
\[
 (f_1,\ldots,f_m)=\bigl(x,y,a^2+b^2,(A_\gamma,B_\gamma)_{\gamma\in\mathcal J}\bigr),
 \qquad m=3+2|\mathcal J|.
\]
Let $\mathcal A$ be the set of integral solutions of $F(\mathbf v)=N$
with $(x,y)\bmod M\in\mathcal C$. For a tuple of positive integers
$\boldsymbol\ell=(\ell_1,\ldots,\ell_m)$, let
\[
 \mathcal A_{\boldsymbol\ell}
 =\{\mathbf v\in\mathcal A:\ell_j\mid f_j(\mathbf v)\ (1\le j\le m)\},
 \qquad \mu(\boldsymbol\ell)=\prod_{j=1}^m\mu(\ell_j).
\]
For squarefree $d$ with $(d,M)=1$, the divisor identity of
She, Sun and Zhou \cite[(2.2)]{SSZ}, applied to these $m$ factors, gives
\begin{equation}\label{eq:lattice-divisor-sum}
\begin{aligned}
 T_d
 &=\sum_{\mathbf v\in\mathcal A}\1_{d\mid P_{\mathcal J}(\mathbf v)}\\
 &=\mu(d)\sum_{\mathbf v\in\mathcal A}
     \sum_{\substack{[\ell_1,\ldots,\ell_m]=d\\
                     \ell_j\mid f_j(\mathbf v)\ (1\le j\le m)}}
     \mu(\boldsymbol\ell)\\
 &=\mu(d)\sum_{[\ell_1,\ldots,\ell_m]=d}
     \mu(\boldsymbol\ell)\,|\mathcal A_{\boldsymbol\ell}|.
\end{aligned}
\end{equation}
In particular $T_1=|\mathcal A|$.
Since $(P_{\mathcal J}(\mathbf v),M)=1$ on $\mathcal A$, we have
\[
 S(\mathcal J)=\sum_{d\mid\Pi(z)}\mu(d)T_d,\qquad
 \Pi(z)=\prod_{\substack{p\le z\\p\nmid M}}p.
\]

For a tuple with $[\ell_1,\ldots,\ell_m]=d$ and $p\mid d$, let
\[
 \mathcal V_p(\boldsymbol\ell)=
 \{\mathbf v\bmod p:f_j(\mathbf v)\equiv0\pmod p
                       \text{ for every }j\text{ with }p\mid\ell_j\}.
\]
Let
\[
 |\mathcal A_{\boldsymbol\ell}|=G(\boldsymbol\ell)+E(\boldsymbol\ell),
 \qquad
 G(\boldsymbol\ell)=\mathcal X\prod_{p\mid d}
      \frac{\sigma_p(N;\mathcal V_p(\boldsymbol\ell))}{\sigma_p(N)}.
\]
Applying the same divisor identity inside each local density gives
\begin{align*}
 \mu(d)\sum_{[\ell_1,\ldots,\ell_m]=d}\mu(\boldsymbol\ell)G(\boldsymbol\ell)
 &=\mathcal X\prod_{p\mid d}
       \frac{\sigma_p(N;p\mid P_{\mathcal J})}{\sigma_p(N)}
 =\mathcal X h_{\mathcal J}(d),
\end{align*}
where $h_{\mathcal J}(d)=\prod_{p\mid d}h_{\mathcal J}(p)$.
Substituting in \eqref{eq:lattice-divisor-sum}, we obtain
\begin{align*}
 T_d&=\mathcal X h_{\mathcal J}(d)
     +\mu(d)\sum_{[\ell_1,\ldots,\ell_m]=d}
        \mu(\boldsymbol\ell)E(\boldsymbol\ell)\\
    &\eqqcolon\mathcal X h_{\mathcal J}(d)+R_d.
\end{align*}

We first bound the remainder $R_d$. To apply Lemma~\ref{lem:waibel-four},
we write $|\mathcal A_{\boldsymbol\ell}|$ as a sum of lattice counts.
For $j\ne3$, the condition $\ell_j\mid f_j(\mathbf v)$ is linear.
For $p\mid\ell_3$ with $p\equiv1\pmod4$, fix $i_p^2\equiv-1\pmod p$. Then
\[
 \1_{p\mid a^2+b^2}
 =\1_{p\mid a-i_pb}+\1_{p\mid a+i_pb}
  -\1_{p\mid a,\ p\mid b}.
\]
For $p\mid\ell_3$ with $p\equiv3\pmod4$, the condition is simply $p\mid a,\ p\mid b$.

For the conditions at $M$, let $q=\prod_{p\mid M}p$. By the definition of
$\mathcal C$, $(xy,M)=1$ on $\mathcal A$. Thus $(x,q)=1$ and there is a
unique $\mathbf c=(c_1,c_2,c_3)\equiv x^{-1}(y,a,b)\pmod q$.
On $F=N$, we have $N-x^2-y^2=2Ht$ and
$t\equiv x^2(c_2^2+c_3^2)\pmod q$. Hence the admissible triples
$\mathbf c\bmod q$ form the set $\mathcal D$ given by
\[
 (c_1,q)=1,\qquad (c_2^2+c_3^2,H)=1,\qquad
 \left(\frac{2H(c_2^2+c_3^2)}p\right)=-1\quad(p\mid W).
\]
Here $r\parallel 2Ht$ is equivalent to $r\nmid t$ for $r\mid H$.
The conditions at $2$ and $3$ follow from $(xy,6)=1$ and
$N\equiv4\pmod{24}$. Using
$\1_{(x,q)=1}=\sum_{e\mid(x,q)}\mu(e)$, we obtain on $F=N$
\[
 \1_{(x,y)\bmod M\in\mathcal C}
 =\sum_{\mathbf c\in\mathcal D}\sum_{e\mid q}\mu(e)
   \1_{e\mid x}\,\1_{(y,a,b)\equiv x\mathbf c\bmod q}.
\]
Each term imposes homogeneous linear congruences modulo divisors of $qd$,
so its solutions form a lattice $\Lambda$ with
\[
 qd\Z^4\subseteq\Lambda\subseteq\Z^4,
 \qquad [\Z^4:\Lambda]\le(qd)^4.
\]
Since $|\mathcal D|\le q^3$ and $2^{\omega(q)}\le q$, the number of
lattice counts in this signed sum is at most $q^4 3^{\omega(\ell_3)}$.

For each $\Lambda$ choose a basis matrix $B$, so that $\Lambda=B\Z^4$. Let
\[
 F_B(\mathbf u)=F(B\mathbf u)=\tfrac12\mathbf u^{\mathsf T}Q_B\mathbf u,
 \qquad Q_B=B^{\mathsf T}
 \begin{pmatrix}
  2 & 0 & 0  & 0  \\
  0 & 2 & 0  & 0  \\
  0 & 0 & 4H & 0  \\
  0 & 0 & 0  & 4H
 \end{pmatrix}B.
\]
Since $\mathbf u\mapsto B\mathbf u$ is a bijection from $\Z^4$ onto $\Lambda$,
\begin{equation}\label{eq:lattice-representation-count}
 r(F_B,N)\coloneqq\#\{\mathbf u\in\Z^4:F_B(\mathbf u)=N\}
 =\#\{\mathbf v\in\Lambda:F(\mathbf v)=N\}.
\end{equation}
Let $m_B=|\det B|$. Siegel's formula for the genus average
\cite[\S1.1, (1)--(2)]{Waibel} in rank four gives
\begin{align*}
 r(\operatorname{gen}F_B,N)&=\frac{4\pi^2N}{\sqrt{\det Q_B}}
      \prod_p\sigma_{p,B}(N),\\
 \sigma_{p,B}(N)&=\lim_{e\to\infty}p^{-3e}
 \sum_{\substack{\mathbf u\bmod p^e\\F_B(\mathbf u)\equiv N\bmod p^e}}1.
\end{align*}
For $e>v_p(m_B)$, the Smith normal form of $B$ shows that each residue
in $B\mathcal O_p^4\bmod p^e$ has $p^{v_p(m_B)}$ preimages under
$\mathbf u\mapsto B\mathbf u\bmod p^e$. Hence
\[
 \sigma_{p,B}(N)=|\det B|_p^{-1}\sigma_p(N;B\mathcal O_p^4).
\]
Since $\det Q_B=64H^2m_B^2$ and $\sigma_\infty(N)=\pi^2N/(2H)$,
the product formula $\prod_p|\det B|_p^{-1}=m_B$ gives
\[
 r(\operatorname{gen}F_B,N)=\frac{\sigma_\infty(N)}{m_B}
 \prod_p\frac{\sigma_p(N;B\mathcal O_p^4)}{|\det B|_p}
 =\sigma_\infty(N)\prod_p\sigma_p(N;B\mathcal O_p^4).
\]
The sum of these genus averages is $G(\boldsymbol\ell)$. To see this,
the choices of $\mathbf c\bmod q$ and $e\mid q$ separate over $p\mid M$
by the Chinese remainder theorem. At $p\mid\ell_3$, the expansion for
$a^2+b^2$ restores the condition $p\mid f_3$. Thus the sum is
\begin{align*}
 &\sigma_\infty(N)\prod_{p\mid M}\sigma_p(N;\mathcal U_p)
   \prod_{p\mid d}\sigma_p(N;\mathcal V_p(\boldsymbol\ell))
   \prod_{p\nmid Md}\sigma_p(N)
 =G(\boldsymbol\ell).
\end{align*}
It follows that $E(\boldsymbol\ell)$ is the same signed sum of
$r(F_B,N)-r(\operatorname{gen}F_B,N)$. The level of $Q_B$ divides
$2\det Q_B$, and
\[
 \det Q_B=64H^2[\Z^4:\Lambda]^2\le64H^2(qd)^8.
\]
If $F_B$ has content $c_B>1$, both representation numbers vanish unless
$c_B\mid N$. When $c_B\mid N$, we apply Lemma~\ref{lem:waibel-four} to
$F_B/c_B$ and $N/c_B$; the level of $Q_B/c_B$ divides that of $Q_B$.
Thus, uniformly in $B$,
\[
 |r(F_B,N)-r(\operatorname{gen}F_B,N)|\ll_\eps
 N^{1/2+\eps}(HMd)^{C_1}
\]
for an absolute $C_1$. Each $p\mid d$ divides a nonempty subset of
the $\ell_j$, so there are $(2^m-1)^{\omega(d)}$ tuples with
$[\ell_1,\ldots,\ell_m]=d$. Since $m\le7$, summing over the tuples
and their lattice counts gives
\[
 |R_d|\ll_\eps N^{1/2+\eps}(HMd)^C
\]
for some absolute $C$. Choose $0<\eps<1/16$ and
$(C+1)\tau_0<1/16$. Since $HM=N^{o(1)}$, we obtain
\[
 \sum_{\substack{d\le N^{\tau_0}\\(d,M)=1}}\mu^2(d)|R_d|
 \ll N^{1/2+\eps+(C+1)\tau_0+o(1)}\ll N^{3/4}.
\]

It remains to check the sieve condition for the local factors.
For $p\nmid M$, the density calculation in the proof of
Lemma~\ref{lem:mass} gives $\sigma_p(N)\gg1$.
Each of $x=0$, $y=0$, $A_\gamma=0$ and
$B_\gamma=0$ restricts $F$ to a ternary form of rank three. For the last
two conditions, this follows since the coefficient vector has squared
Euclidean norm $2H$, which is nonzero modulo $p$. Each such section
has $O(p^2)$ solutions modulo $p$. The condition $t=0$ gives
$O(p)$ choices for $(a,b)$ and $O(p)$ choices for $(x,y)$.
Every nonzero solution lifts nonsingularly, while the origin contributes
$O(p^{-2})$ to the density. Consequently
\[
 h_{\mathcal J}(p)\ll\frac1p
 \qquad(p\nmid M,\ |\mathcal J|\le2),
\]
uniformly in $N$ and $\mathcal J$. Since every prime outside $M$
exceeds $w$, these densities are less than $1$ for large $N$.
Mertens' theorem gives, for some absolute $\kappa$,
\begin{equation}\label{eq:lattice-dimension}
 \prod_{\substack{u\le p<v\\p\nmid M}}(1-h_{\mathcal J}(p))^{-1}
 \le \left(\frac{\log v}{\log u}\right)^\kappa
       \left(1+O\!\left(\frac1{\log u}\right)\right)\qquad(2\le u<v).
\end{equation}
The constants here are absolute for $|\mathcal J|\le2$. By the local
calculation in Lemma~\ref{lem:mass}, even one admissible pair of classes
gives $\mathcal X\gg N/(M^2\log(2M))$, since
$\prod_{p\nmid M}\sigma_p(N)\gg1$. Hence \eqref{eq:lattice-dimension}
gives $\mathcal M(\mathcal J)\ge N^{1-o(1)}$.
We can now apply Motohashi's fundamental lemma
\cite[\S2.2, Theorem~7]{Mot}. In that theorem take
\[
 q=1,\qquad y=D=N^{\tau_0},\qquad
 s=\frac{\log D}{\log z}=s_0,
 \qquad
 \frac{\delta(p)}p=
 \begin{cases}
 h_{\mathcal J}(p),&p\nmid M,\\
 0,&p\mid M.
 \end{cases}
\]
The hypothesis on the local factors follows from
\eqref{eq:lattice-dimension}. Hence
\begin{equation}\label{eq:lattice-fundamental}
 \bigl|S(\mathcal J)-\mathcal M(\mathcal J)\bigr|
 \ll \mathcal M(\mathcal J)s_0^{-s_0/2}
     +\sum_{\substack{d\mid\Pi(z)\\d\le D}}|R_d|.
\end{equation}
Since $\mathcal M(\mathcal J)\ge N^{1-o(1)}$, the sum of the remainders
is $O(N^{-1/4+o(1)}\mathcal M(\mathcal J))$. This proves the lemma.
\end{proof}

\section{Proof of Proposition~\ref{prop:rotations}}\label{sec:finish}

Fix $0<\delta<\eta<1/100$. Let $\tau_0$ be the constant in
Lemma~\ref{lem:latticesieve}, and let
\[
 z=N^\alpha,\qquad s_0=\tau_0/\alpha,\qquad E=s_0^{-s_0/2},
 \qquad 0<\alpha<\delta.
\]
We first compare $|\mathcal B|$ with
$|\mathcal C_0|\mathcal Y$, and then estimate the number of points
$\mathbf v\in\mathcal B$ for which $Z(\mathbf v)=0$.

\begin{lemma}\label{lem:fraction}
For all sufficiently small fixed $\alpha$ and all sufficiently large
$N$ in terms of $\delta,\eta,\alpha$, we have
\[
 |\mathcal B|\ll_{\delta,\eta}\alpha^{-3}|\mathcal C_0|\mathcal Y.
\]
\end{lemma}
\begin{proof}
Let $z_1=N^\delta$ and $z_3=N^{1/2-\eta}$. By
Lemmas~\ref{lem:latticesieve}, \ref{lem:mass} and~\ref{lem:C_0_size},
together with $X_M\asymp N/(\varphi(M)^2L^2)$, we have
\[
 \frac{|\mathcal B|}{|\mathcal C_0|\mathcal Y}
 \ll \left(\frac{L}{\log z}\right)^2
      \frac{V_3(z)}{V_3(z_3)}\frac{V_1(z)}{V_1(z_1)}.
\]
All prime divisors of $M$ are below $z$ for sufficiently large $N$.
By \eqref{eq:localg},
\[
 \sum_{p\ge z}|g(p)-1/p|
 \ll\sum_{p\ge z}p^{-2}+\sum_{\substack{p\ge z\\p\mid N}}p^{-1}
 \ll z^{-1}+\frac{L}{z\log z}=o(1).
\]
Thus Mertens' theorem in arithmetic progressions gives, for $j=1,3$,
\[
 \frac{V_j(z)}{V_j(z_j)}
 =(1+o(1))\prod_{\substack{z\le p<z_j\\p\equiv j\bmod4}}(1-1/p)^{-1}
 =(1+o(1))\left(\frac{\log z_j}{\log z}\right)^{1/2}.
\]
It follows that
\[
 \frac{|\mathcal B|}{|\mathcal C_0|\mathcal Y}
 \ll \alpha^{-2}\frac{\sqrt{(1/2-\eta)\delta}}{\alpha}
 \ll_{\delta,\eta}\alpha^{-3}.\qedhere
\]
\end{proof}

\begin{lemma}\label{lem:bad}
For sufficiently small fixed $\alpha$,
\[
 \#\{\mathbf v\in\mathcal B: Z(\mathbf v)=0\}\ll (E+o(1))|\mathcal B|,
\]
where the implied constant is absolute.
\end{lemma}
\begin{proof}
By \eqref{eq:lattice-moments},
\begin{align*}
 \sum_{\mathbf v\in\mathcal B} Z(\mathbf v)
 &=\sum_{\gamma\in\Gamma} S(\{\gamma\}),\\
 \sum_{\mathbf v\in\mathcal B} Z(\mathbf v)^2
 &=\sum_{\gamma\in\Gamma} S(\{\gamma\})
   +\sum_{\substack{\gamma,\gamma'\in\Gamma\\\gamma\ne\gamma'}}
           S(\{\gamma,\gamma'\}).
\end{align*}
We shall estimate these sums by Lemma~\ref{lem:latticesieve}.
The same lemma gives
\[
 |\mathcal B|=\mathcal M(\emptyset)(1+O(E)+o(1)).
\]

Fix $\gamma\in\Gamma$ and a prime $p\le z$ with $p\nmid M$.
Let $b_p$ be the local proportion excluded by $p\mid A_\gamma B_\gamma$
among the solutions with $p\nmid xyt$. In the coordinates
$(U,V)=(A_\gamma(a,b),B_\gamma(a,b))$, these solutions satisfy
\[
 x^2+y^2+U^2+V^2\equiv N\pmod p,\qquad xy(U^2+V^2)\not\equiv0\pmod p.
\]
The change of variables has determinant $2H$, which is a unit modulo $p$.
The excluded solutions have $(U,V)=(s,0)$ or $(0,s)$ with
$s\in\Z_p^*$. All solutions lift nonsingularly, since $x$ is a unit.
Hence, by the local count in Lemma~\ref{lem:mass},
\[
 b_p=\frac{\sigma_p(N;p\nmid xyt,\ p\mid A_\gamma B_\gamma)}
           {\sigma_p(N;p\nmid xyt)}
 =\frac{2\sum_{s\in\Z_p^*}\nu_p(N-s^2)}
        {(p-1)^2(1-g(p))(p-\chi_4(p))}.
\]
This is independent of $\gamma$. By \eqref{eq:unit-solutions},
$\nu_p(N-s^2)=p+O(1)$ unless $s^2\equiv N\pmod p$.
There are at most two exceptional values, for which
$\nu_p(0)\le2(p-1)$. Consequently,
\[
 \sum_{s\in\Z_p^*}\nu_p(N-s^2)=p(p-1)+O(p),\qquad
 b_p=\frac2p+O(p^{-2}),
\]
uniformly in $N$. Since $(A_\gamma B_\gamma,M)=1$, we obtain
\begin{equation}\label{eq:angular-product}
 \frac{\mathcal M(\{\gamma\})}{\mathcal M(\emptyset)}
 =\prod_{\substack{w<p\le z\\p\nmid M}}(1-b_p)
 \eqqcolon G\asymp \left(\frac{\log w}{\log z}\right)^2.
\end{equation}
Here the last estimate follows from Mertens' theorem and
\[
 \sum_{\substack{p\mid M\\p>w}}\frac1p
 \le \frac{k}{L^2}+\frac{\log W}{w\log w}=o(1).
\]

Now fix distinct $\gamma,\gamma'\in\Gamma$ and write
$c+id=\gamma'\overline\gamma$. Since $\gamma,\gamma'$ are nonassociate
and have norm $H$,
\[
 cd\ne0,\qquad c^2+d^2=H^2,\qquad |cd|\le H^2.
\]
In the coordinates above,
\[
 H A_{\gamma'}=cU-dV,\qquad H B_{\gamma'}=dU+cV.
\]
If $p\nmid cd$, the solutions excluded by the two choices are disjoint:
neither $cU-dV$ nor $dU+cV$ vanishes at $(s,0)$ or $(0,s)$ for
$s\in\Z_p^*$. If $p\mid cd$, exactly one of $c,d$ vanishes modulo $p$,
since $p\nmid H$, and the excluded sets coincide. It follows that
\[
 \frac{\mathcal M(\{\gamma,\gamma'\})}{\mathcal M(\emptyset)G^2}
 =\prod_{\substack{p\le z\\p\nmid Mcd}}\frac{1-2b_p}{(1-b_p)^2}
  \prod_{\substack{p\le z,\ p\nmid M\\p\mid cd}}\frac1{1-b_p}.
\]
The first product is at most $1$. Since $b_p\ll1/p$ and
\[
 \sum_{\substack{p\mid cd\\p>w}}\frac1p
 \le\frac{\log|cd|}{w\log w}
 \le\frac{2\log H}{w\log w}=o(1),
\]
we conclude that
\[
 \mathcal M(\{\gamma,\gamma'\})
 \le (1+o(1))\mathcal M(\emptyset)G^2,
\]
uniformly in $\gamma\ne\gamma'$.

In this proof let $K=|\Gamma|$. Applying Lemma~\ref{lem:latticesieve} to each term
in the two moment sums gives
\begin{align*}
 \sum_{\mathbf v\in\mathcal B} Z(\mathbf v)
 &=|\mathcal B|KG(1+O(E)+o(1)),\\
 \sum_{\mathbf v\in\mathcal B} Z(\mathbf v)^2
 &\le |\mathcal B|\bigl(KG+K(K-1)G^2\bigr)(1+O(E)+o(1)).
\end{align*}
Since $K\asymp L^4$, \eqref{eq:angular-product} implies $KG\to\infty$.
For sufficiently small fixed $\alpha$, the first sum is positive when
$N$ is large. Cauchy--Schwarz therefore gives
\begin{equation}\label{eq:zero-count}
 \#\{\mathbf v\in\mathcal B:Z(\mathbf v)=0\}
 \le |\mathcal B|-
 \frac{\bigl(\sum_{\mathbf v\in\mathcal B}Z(\mathbf v)\bigr)^2}
      {\sum_{\mathbf v\in\mathcal B}Z(\mathbf v)^2}.
\end{equation}
Substituting the two moment estimates, we obtain
\[
 \#\{\mathbf v\in\mathcal B:Z(\mathbf v)=0\}
 \ll \bigl(E+(KG)^{-1}+o(1)\bigr)|\mathcal B|
 \ll (E+o(1))|\mathcal B|.\qedhere
\]
\end{proof}

\begin{proof}[Proof of Proposition~\ref{prop:rotations}]
The sets $\mathcal T_\xi$ are disjoint subsets of $\mathcal B$ for
sufficiently large $N$. By Lemmas~\ref{lem:fraction} and~\ref{lem:bad},
\[
 \sum_{\xi\in\mathcal C_0}\#\{\mathbf v\in\mathcal T_\xi:Z(\mathbf v)=0\}
 \le \#\{\mathbf v\in\mathcal B:Z(\mathbf v)=0\}
 \ll_{\delta,\eta}\alpha^{-3}\bigl(E+o(1)\bigr)|\mathcal C_0|\mathcal Y.
\]
Fix $0<\eps<1$. Since $\alpha^{-3}E\to0$ as $\alpha\to0^+$,
the last bound is at most $\tfrac12\eps|\mathcal C_0|\mathcal Y$
for all sufficiently small fixed $\alpha$ in terms of
$\delta,\eta,\eps$ and then all sufficiently large $N$.
Therefore,
\begin{multline*}
 \#\{\xi\in\mathcal C_0:
     \#\{\mathbf v\in\mathcal T_\xi:Z(\mathbf v)=0\}>\eps\mathcal Y\}\\
 \le\frac{1}{\eps\mathcal Y}
      \sum_{\xi\in\mathcal C_0}\#\{\mathbf v\in\mathcal T_\xi:Z(\mathbf v)=0\}
 \le\tfrac12|\mathcal C_0|.
\end{multline*}
For every other class $\xi\in\mathcal C_0$,
\[
 \#\{\mathbf v\in\mathcal T_\xi:Z(\mathbf v)>0\}
 \ge|\mathcal T_\xi|-\eps\mathcal Y,
\]
as required.
\end{proof}

\section*{Acknowledgements}
The author thanks Max Xu for inviting him to the Arithmetic Randomness workshop and
for his hospitality. The final part of this work was completed during the workshop.

\section*{AI disclosure}
 GPT was used in my workspace, both in
the exploratory research phase and during the writing process.

\end{document}